\documentclass[11pt,a4paper]{article}
\usepackage[T1]{fontenc}
\usepackage{lmodern,amsmath,amssymb,amsthm}
\usepackage[hmargin=29mm,vmargin=27mm]{geometry}
\usepackage{microtype,booktabs,enumitem,needspace}
\usepackage[numbers,sort&compress]{natbib}
\usepackage[hidelinks,bookmarksnumbered]{hyperref}
\usepackage{bookmark}
\hypersetup{
  pdftitle={Tridiagonal operators on weighted Orlicz sequence spaces: weight ratios and exact essential norms},
  pdfauthor={Martin Pavlov and Boyan Zlatanov},
  pdfkeywords={Weighted Orlicz sequence space, tridiagonal operator, weighted shift, compactness, essential norm},
  pdflang={en}}
\newtheoremstyle{citedplain}{}{}{\itshape}{}{\bfseries}{.}{.5em}
  {\thmname{#1}\thmnumber{ #2}\thmnote{~\textnormal{#3}}}
\newtheoremstyle{citeddefinition}{}{}{\normalfont}{}{\bfseries}{.}{.5em}
  {\thmname{#1}\thmnumber{ #2}\thmnote{~\textnormal{#3}}}
\theoremstyle{citedplain}
\newtheorem{theorem}{Theorem}[section]
\newtheorem{lemma}[theorem]{Lemma}
\newtheorem{proposition}[theorem]{Proposition}
\newtheorem{corollary}[theorem]{Corollary}
\theoremstyle{citeddefinition}
\newtheorem{definition}[theorem]{Definition}
\newtheorem{example}[theorem]{Example}
\newtheorem{counterexample}[theorem]{Counterexample}
\theoremstyle{remark}
\newtheorem{remark}[theorem]{Remark}
\numberwithin{equation}{section}
\newcommand{\R}{\mathbb R}
\newcommand{\N}{\mathbb N}
\newcommand{\essnorm}[1]{\lVert #1\rVert_{\mathrm e}}
\newcommand{\supp}{\operatorname{supp}}
\setlist{itemsep=2pt,topsep=5pt,listparindent=1.5em}
\setlist[enumerate,1]{label=\textnormal{(\roman*)},leftmargin=*}
\setlist[enumerate,2]{label=\textnormal{(\alph*)},leftmargin=*}
\allowdisplaybreaks[1]

\title{\Large\bfseries Tridiagonal operators on weighted Orlicz sequence spaces:\\[2pt]
  weight ratios and exact essential norms}
\author{Martin Pavlov \quad and \quad Boyan Zlatanov\thanks{Corresponding author.}\\[6pt]
  \small Faculty of Mathematics and Informatics, University of Plovdiv Paisii Hilendarski\\
  \small 24 Tsar Assen Str., 4000 Plovdiv, Bulgaria\\[5pt]
  \small\begin{tabular}{@{}c@{\qquad}c@{}}
   \href{mailto:mpavlov@uni-plovdiv.bg}{mpavlov@uni-plovdiv.bg} &
   \href{mailto:bobbyz@uni-plovdiv.bg}{bobbyz@uni-plovdiv.bg}\\
   \href{https://orcid.org/0009-0009-6294-5660}{ORCID 0009-0009-6294-5660} &
   \href{https://orcid.org/0000-0002-5857-9372}{ORCID 0000-0002-5857-9372}
  \end{tabular}}
\date{}

\begin{document}
\maketitle
\vspace{-1.8em}

\begin{abstract}
We study tridiagonal operators on real weighted Orlicz sequence spaces with the Luxemburg norm. When adjacent weight ratios are bounded above and away from zero, boundedness and compactness correspond to boundedness and decay to zero of the three diagonals, respectively. Without assuming doubling, we obtain sharp essential-norm estimates depending on the limiting ratios. For weights decreasing by at most a factor of two, the optimal comparison constants with the sum of the diagonal limit superiors in modulus are one quarter and two. The lower estimate does not require weak convergence of normalized coordinate vectors to zero. If weights tend to infinity and the Orlicz function is asymptotic at zero to a positive multiple of a power of exponent at least one, the corresponding weighted Orlicz and power spaces coincide and essential norms agree for all bounded operators. Exact formulas follow for convergent normalized diagonals.


\end{abstract}

\section{Introduction}\label{sec:intro}

We study operators on real sequence spaces. A tridiagonal matrix combines a diagonal multiplier with two weighted shifts acting in opposite directions. On the classical space \(\ell_p\), \(1\le p<\infty\), both shifts have norm one. A weight can affect the two shifts in opposite ways. For example, on \(\ell_2(\omega)\) with \(\omega_n=n!\), the backward shift is compact and the forward shift is unbounded (Example~\ref{rem:schatten}). We study how the ratios of consecutive weights affect boundedness, compactness and the essential norm of the matrix.

For a real sequence \(d=(d_n)\), the multiplication operator \(M_dx=(d_nx_n)_n\) on \(\ell_p\) is bounded if and only if \(d\in\ell_\infty\) and compact if and only if \(d\in c_0\). For bounded \(M_d\) one has \(\essnorm{M_d}=\limsup_n|d_n|\). Castillo, Chaparro and Chaparro~\cite[Theorems~2.1, 3.2 and~4.4]{Castillo2025}, in a recent article in the Gulf Journal of Mathematics, established the corresponding norm, compactness and essential-norm formulas on weighted power sequence spaces. Their work provides the single-diagonal case against which we compare our estimates for three interacting diagonals. A lower bidiagonal matrix associated with a generalized difference operator on \(\ell_p\) is compact if and only if both diagonals tend to zero~\cite[Theorems~3.17(6) and~3.18]{ElShabrawy2022}.

For real sequences \(a=(a_n)\), \(b=(b_n)\) and \(c=(c_n)\), consider the tridiagonal matrix
\begin{equation}\label{eq:T}
(Tx)_n=b_{n-1}x_{n-1}+a_nx_n+c_nx_{n+1},\qquad n\ge1,\qquad b_0x_0=0.
\end{equation}

The coefficient \(b_n\) carries the \(n\)-th coordinate to position \(n+1\), while \(c_n\) carries the \((n+1)\)-st coordinate to position \(n\). On a complex weighted Hilbert sequence space, Caicedo, Ramos-Fern\'andez and Salas-Brown~\cite[Theorems~2.1, 3.2 and~4.1]{Caicedo2023} characterized boundedness and compactness and estimated the essential norm. Writing \(\delta_n=\|e_n\|\) for the norm of the \(n\)-th unit vector, their tests involve \(a_n\), \(b_n\delta_{n+1}/\delta_n\) and \(c_n\delta_n/\delta_{n+1}\). The two ratios are reciprocal.

On the Orlicz sequence space \(\ell_\varphi\) generated by an Orlicz function \(\varphi\), Ramos-Fern\'andez and Salas-Brown~\cite[Theorem~3.2]{RamosSalas2020} obtained the same essential-norm formula for \(M_d\) as on \(\ell_p\). Related results for diagonal operators on K\"othe sequence spaces and for multipliers between different spaces appear in~\cite{KiwerskiTomaszewski,Rivera2024,Schep2023}. For the weighted Orlicz space \(\ell_\varphi(\omega)\) generated by \(\varphi\) and a positive weight \(\omega=(\omega_n)\), we follow~\cite{Fuentes1988,Zlatanov2013} and use the modular \(\sum_n\omega_n\varphi(x_n)\). This convention agrees with Section~5 of~\cite{Ramos2025}. It is important here because placing the weight inside the argument of \(\varphi\) generally changes the coordinate norms.

In the Gulf Journal of Mathematics, Quevedo-Enciso, Ramos-Fern\'andez and Salas-Brown~\cite[Theorem~4.1]{Quevedo2026} characterized compactness for bounded pointwise continuous operators on complex K\"othe sequence spaces with the Fatou property. Their criterion also holds over \(\R\). Tridiagonal matrices are pointwise continuous because each output coordinate involves only finitely many input coordinates. Our aim is to turn this abstract compactness criterion into explicit tests on the coefficients and to obtain quantitative estimates that remain valid without a weak-null assumption on the normalized coordinates.

Ramos-Fern\'andez, Ramos-Salas and Salas-Brown~\cite[Theorems~6 and~7]{Ramos2025} considered~\eqref{eq:T} on the complex weighted Orlicz space under the restriction \(1\le\omega_n/\omega_{n+1}\le2\). Their Theorem~6 characterizes boundedness by \(a,b,c\in\ell_\infty\). Under global doubling of \(\varphi\), their Theorem~7 states that the essential norm is comparable to the sum of the limit superiors of \(|a_n|,|b_n|,|c_n|\). Two questions arise. Which estimates persist for increasing or oscillating weights, even when doubling fails? When can one compute the essential norm of the entire matrix, including the interaction of its diagonals?

Theorem~\ref{prop:ratio} answers the first question when the adjacent ratios and their reciprocals are bounded. The essential-norm estimates involve only the limit superiors of the two ratios. Neither the estimates nor the compactness criterion requires doubling. For the nonincreasing weights of~\cite{Ramos2025}, we obtain the optimal constants \(1/4\) and \(2\) in this comparison. The lower estimate follows by restricting the operator to suitably separated coordinates. The argument is independent of weak convergence of the normalized unit vectors. We explain why the latter can fail even under global doubling and distinguish the comparison in~\cite[Theorem~7]{Ramos2025} from a numerical bound used in its proof.

Theorem~\ref{prop:power} answers the second question when \(\omega_n\to\infty\) and \(\varphi(t)\sim\kappa t^p\) as \(t\downarrow0\), with \(\kappa>0\) and \(1\le p<\infty\). These hypotheses allow arbitrarily large jumps between successive weights. Far enough out in the sequence, the Luxemburg norm is uniformly close to a fixed multiple of the weighted \(\ell_p\) norm. Consequently every bounded operator on the common space has the same essential norm for both norms. For convergent normalized diagonals the computation reduces to a constant-coefficient Toeplitz operator. In particular, the signs of the limiting coefficients enter the exact formula for \(p=2\).

In a companion preprint~\cite{PavlovZlatanov2026}, we study finite-band operators between real Musielak--Orlicz sequence spaces through diagonal multipliers and operator tails. That work also contains an essential-norm comparison for tridiagonal operators with restricted decreasing weights. Here we develop the dependence on adjacent weight ratios in both directions, determine the optimal constants for prescribed limiting ratios and establish equality of essential norms under asymptotic power growth at zero. Section~\ref{sec:related} explains the common ground and the differences between the two investigations.

After the preliminaries in Section~\ref{sec:prelim}, we state the main results in Section~\ref{sec:main} and prove them in Section~\ref{sec:proofs} using the estimates of Section~\ref{sec:aux}. Sections~\ref{sec:applications} and~\ref{sec:weak} treat shifts, limiting coefficients and weak convergence. We compare our results with earlier work in Section~\ref{sec:related} and give examples and counterexamples in Section~\ref{sec:examples}.

\section{Preliminaries}\label{sec:prelim}

All our results concern vector spaces over the real field \(\R\). Operators and functionals are real-linear, and all matrix entries are real. In particular, the essential norm is the distance to the compact real-linear operators. In Section~\ref{sec:related} we explain how to obtain the real forms of results originally stated over the complex field.

We write \(\N=\{1,2,\ldots\}\) and \(\ell^0=\R^{\N}\) for the space of all real sequences with coordinatewise operations. For a normed space \(X\), let \(B_X=\{x\in X:\|x\|_X\le1\}\) and let \(X^*\) denote its continuous dual with norm \(\|f\|_{X^*}=\sup_{x\in B_X}|f(x)|\). Subscripts on norms are omitted when the space is clear.

We use \(\to\) for norm convergence and \(\rightharpoonup\) for weak convergence, unless another mode of convergence is specified. Coordinatewise convergence of \(z^{(m)}\) to \(z\) means that \(z_k^{(m)}\to z_k\) for every fixed \(k\). The arrows \(\uparrow\) and \(\downarrow\) indicate monotone convergence from below and from above, respectively. For sequences of vectors, both arrows are understood coordinatewise.

We index sequences by \(\N\) unless otherwise indicated. We denote the integers by \(\mathbb Z\) and use \(\ell_p(\mathbb Z)\) for the space of real bilateral sequences with summable \(p\)-th powers in modulus. The subscript \(\mathbb C\) in Section~\ref{sec:related} denotes complexification. We write \(f\sim g\) if \(f/g\to1\), and \(\log\) denotes the natural logarithm.

For a sequence \(x=(x_n)\), the operations \(|x|\) and \(x\mathbf1_A\) are coordinatewise, where \(\mathbf1_A\) is the indicator of \(A\subseteq\N\). We denote the \(n\)-th unit vector by \(e_n\). The spaces \(\ell_\infty\), \(c_0\) and \(c_{00}\) consist of bounded sequences, sequences tending to zero and finitely supported sequences, respectively. We denote the cone of nonnegative sequences in \(\ell_1\) by \(\ell_1^+\). Let \(I\) be the identity. For \(N\ge0\) let \(P_Nx=\sum_{n=1}^Nx_ne_n\) and \(Q_N=I-P_N\), with \(P_0=0\). For \(A\subseteq\N\), \(P_Ax=x\mathbf1_A\) denotes the projection onto the coordinates in \(A\). The support of \(x\) is \(\supp x=\{n:x_n\ne0\}\).

For Banach spaces \(X\) and \(Y\), we denote the spaces of bounded and compact linear operators from \(X\) to \(Y\) by \(\mathcal L(X,Y)\) and \(\mathcal K(X,Y)\), respectively. We write \(\|\cdot\|_{X\to Y}\) for the operator norm. The essential norm \(\essnorm{S}^{X\to Y}\) is the distance from \(S\) to \(\mathcal K(X,Y)\). We omit the spaces when clear. The multiplier \(M_d\) acts by \((M_dx)_n=d_nx_n\). The space \(\mathcal M(X,Y)\) consists of all \(d\) for which \(M_d\in\mathcal L(X,Y)\), with norm \(\|d\|_{\mathcal M(X,Y)}=\|M_d\|_{X\to Y}\). The forward shift \(R\) and the backward shift \(L\) act by \(Rx=(0,x_1,x_2,\ldots)\) and \(Lx=(x_2,x_3,\ldots)\).

A weight \(\omega=(\omega_n)\) is a sequence of finite, strictly positive numbers. For \(1\le p<\infty\), the norm on \(\ell_p(\omega)\) is \(\|x\|_{p,\omega}=(\sum_n\omega_n|x_n|^p)^{1/p}\). Unit weights give \(\ell_p\) with norm \(\|\cdot\|_p\). We write \(\|\cdot\|_\infty\) for the supremum norm. For a positive sequence \(\delta\), the spaces \(c_0(\delta)\) and \(\ell_\infty(\delta)\) are defined by requiring \((\delta_nx_n)_n\) to belong to \(c_0\) and \(\ell_\infty\), respectively. Both carry the norm \(\|x\|_{\infty,\delta}=\sup_n\delta_n|x_n|\).

For a family \(\Phi=(\varphi_n)_n\) of Orlicz functions, we denote its modular by \(\widetilde\Phi\), its sequence space by \(\ell_\Phi\), its Luxemburg norm by \(\|\cdot\|_\Phi\) and its heart by \(h_\Phi\). We put \(\Phi^\omega=(\omega_n\varphi)_n\) and \(\ell_\varphi(\omega)=\ell_{\Phi^\omega}\). For unit weights we use \(\ell_\varphi\) and \(h_\varphi\). We take \(\varphi^{-1}\) on the nonnegative half-line. The coordinate scales are \(s_n=\varphi_n^{-1}(1)\) and \(\delta_n=\|e_n\|_\Phi=1/s_n\). Write \(\widehat e_n=e_n/\delta_n\), \((Ux)_n=\delta_nx_n\) and \(\widehat\Phi=(\widehat\varphi_n)_n\), where \(\widehat\varphi_n(t)=\varphi_n(s_nt)\).

The notation \(X^\times\) denotes the K\"othe dual. We write \(f_y(x)=\sum_nx_ny_n\) for the coordinate pairing, \(\varphi^*\) for the Young conjugate and \(\Phi^*=(\varphi_n^*)_n\). The superscript \(\mathrm O\) in \(\|\cdot\|_{\Phi^*}^{\mathrm O}\) specifies the Orlicz norm. We use \(\Delta_2(0)\) for doubling at zero, \(\nabla_2(0)\) for doubling of the conjugate at zero and \(\delta_2\) for the family condition in~\eqref{eq:delta2}.

For a sequence \(d\), write \(d^*=\limsup_n|d_n|\) and \(d_{>N}=d\mathbf1_{\{n>N\}}\). Let \(r_n=\omega_{n+1}/\omega_n\). Put \(\sigma_N^+=\sup_{n>N}\max\{1,r_n\}\) and \(\sigma_N^-=\sup_{n>N}\max\{1,1/r_n\}\) for \(N\ge0\). Write \(\sigma^\pm=\sigma_0^\pm\) and \(\sigma_\infty^\pm=\lim_N\sigma_N^\pm\). The two limits are unchanged by altering finitely many weights. The inverse ratios are denoted by \(\rho_{n+1}=1/r_n\), with \(\rho_1=0\).

For the main, lower and upper diagonals \(a,b,c\), respectively, put \(S=a^*+b^*+c^*\) when discussing their sum. Normalization by \(U\) gives \(\widehat b_n=b_n\delta_{n+1}/\delta_n\) and \(\widehat c_n=c_n\delta_n/\delta_{n+1}\). Normalization by \((V_{p,\omega}x)_n=\omega_n^{1/p}x_n\) gives \(\widetilde\beta_n=b_nr_n^{1/p}\) and \(\widetilde\gamma_n=c_nr_n^{-1/p}\). We denote the latter matrix by \(\Omega\) and its action by \(T(\Omega)\). The limits of \(a_n,\widetilde\beta_n,\widetilde\gamma_n\), when used, are denoted by \(\alpha,\beta,\gamma\).

The corresponding constant-coefficient operator on \(\ell_p\) is \(T_0=\alpha I+\beta R+\gamma L\). When the shifts on \(\ell_{\widehat\Phi}\) are bounded, we denote their norms by \(C_R\) and \(C_L\). The notation \(C_\tau x=x\circ\tau\) denotes composition with an index map \(\tau\). For \(0<q<\infty\), \(S_q\) denotes the Schatten class of compact Hilbert space operators whose singular values have summable \(q\)-th powers~\cite{Zhu2007}. We use \(o(1)\) for a quantity tending to zero.

\Needspace{7\baselineskip}
\subsection{The Luxemburg norm}\label{sec:mo-prelim}

\begin{definition}[{\cite{LindenstraussTzafriri1977,Musielak1983}}]\label{def:orlicz}
An Orlicz function \(\varphi:\R\to[0,\infty)\) is finite, continuous, even and convex, with \(\varphi(0)=0\) and \(\varphi(t)>0\) for \(t\ne0\). It is an \(N\)-function if \(\varphi(t)/t\to0\) as \(t\downarrow0\) and \(\varphi(t)/t\to\infty\) as \(t\to\infty\).
\end{definition}

For \(0<s<t\), convexity gives \(\varphi(s)\le(s/t)\varphi(t)\). Thus \(\varphi\) is strictly increasing and unbounded on \([0,\infty)\), and \(\varphi^{-1}\) denotes the inverse of this restriction. Whenever a function is specified only for \(t\ge0\), we extend it evenly to \(\R\). In particular, the power function \(t\mapsto t^p\), \(1\le p<\infty\), on the positive half-line gives the Orlicz function \(\varphi(t)=|t|^p\) on \(\R\).

\begin{definition}[{\cite{HudzikYe1990,Musielak1983,Zlatanov2013}}]
A Musielak--Orlicz function is a sequence \(\Phi=(\varphi_n)_n\) of Orlicz functions. Its modular is \(\widetilde\Phi(x)=\sum_{n\ge1}\varphi_n(x_n)\). The Musielak--Orlicz sequence space \(\ell_\Phi\) consists of all \(x\in\ell^0\) such that \(\widetilde\Phi(tx)<\infty\) for some \(t>0\), with Luxemburg norm \(\|x\|_\Phi=\inf\{\lambda>0:\widetilde\Phi(x/\lambda)\le1\}\). The heart \(h_\Phi\) consists of those \(x\) for which \(\widetilde\Phi(tx)<\infty\) for every \(t>0\).
\end{definition}

The Luxemburg norm makes \(\ell_\Phi\) a Banach space~\cite[p.~662]{HudzikYe1990}. In the weighted case the modular is \(\widetilde{\Phi^\omega}(x)=\sum_n\omega_n\varphi(x_n)\). Taking \(\varphi(t)=|t|^p\) gives \(\ell_p(\omega)\).

The following unit ball criterion is the left-continuous case of Musielak's Proposition~1.1~\cite{Musielak1972}. In the notation of his monograph, we apply Theorem~1.8 on p.~4 with \(s=1\) to \(x/C\), using the sequence modular of Definition~7.2 on pp.~33--34~\cite{Musielak1983}.

\begin{proposition}[{\cite{Musielak1972}}]\label{prop:unit-ball}
Let \(x\in\ell^0\) and \(C>0\). Then \(x\in\ell_\Phi\) and \(\|x\|_\Phi\le C\) if and only if \(\widetilde\Phi(x/C)\le1\).
\end{proposition}

The space \(\ell_\Phi\) has the ideal property~\cite[Section~2]{LesnikTomaszewski2021}. If \(x\in\ell_\Phi\) and \(|y_n|\le|x_n|\) for every \(n\), then \(y\in\ell_\Phi\) and \(\|y\|_\Phi\le\|x\|_\Phi\). In particular, \(P_A\), \(P_N\) and \(Q_N\) are contractions on \(\ell_\Phi\).

For each \(n\), put \(s_n=\varphi_n^{-1}(1)\). Proposition~\ref{prop:unit-ball} and the ideal property give
\begin{equation}\label{eq:coordnorms}
\delta_n=\|e_n\|_\Phi=1/s_n,\qquad
\widehat e_n=e_n/\delta_n,\qquad |x_n|\delta_n\le\|x\|_\Phi.
\end{equation}

Define the normalization by
\begin{equation}\label{eq:normalization-map}
(Ux)_n=\delta_n x_n,\qquad \widehat\varphi_n(t)=\varphi_n(s_nt),\qquad
\widehat\Phi=(\widehat\varphi_n)_n.
\end{equation}

Since \(\widetilde{\widehat\Phi}(Ux)=\widetilde\Phi(x)\), the map \(U:\ell_\Phi\to\ell_{\widehat\Phi}\) is a surjective linear isometry. Each \(\widehat\varphi_n\) satisfies \(\widehat\varphi_n(1)=1\).

For \(\Phi=\Phi^\omega\) the normalized functions are \(\varphi(s_nt)/\varphi(s_n)\). This normalization also occurs in the proof of~\cite[Proposition~5]{Fuentes1988}.

\subsection{Doubling and the heart}

\begin{definition}[{\cite[p.~183]{Zlatanov2007}}]\label{def:delta-zero}
An Orlicz function \(\varphi\) satisfies \(\Delta_2(0)\) if there exist \(K,t_0>0\) such that \(\varphi(2t)\le K\varphi(t)\) for every \(0\le t\le t_0\). If it holds for all sufficiently large \(t\), we say that \(\varphi\) satisfies \(\Delta_2\) at infinity. If it holds for all \(t\ge0\) with one constant \(K\), we say that \(\varphi\) satisfies the global \(\Delta_2\) condition.
\end{definition}

\begin{definition}[{\cite[p.~663]{HudzikYe1990}}]\label{def:delta-sequence}
A Musielak--Orlicz function \(\Phi\) satisfies \(\delta_2\), written \(\Phi\in\delta_2\), if there exist \(K,\eta>0\) and \((\varepsilon_n)\in\ell_1^+\) such that, for every \(n\in\N\) and \(t\ge0\),
\begin{equation}\label{eq:delta2}
\varphi_n(t)\le\eta\quad\Longrightarrow\quad
\varphi_n(2t)\le K\varphi_n(t)+\varepsilon_n.
\end{equation}
\end{definition}

If~\eqref{eq:delta2} holds only for \(n\ge n_0\), set \(\varepsilon_n=\varphi_n(2\varphi_n^{-1}(\eta))\) for \(n<n_0\). This extends the condition to all indices and preserves summability. By~\eqref{eq:normalization-map}, \(\Phi\in\delta_2\) if and only if \(\widehat\Phi\in\delta_2\), with the same \(K,\eta\) and \((\varepsilon_n)\).

\begin{definition}[{\cite[pp.~1--18]{LindenstraussTzafriri1977}}]\label{def:basis}
A sequence \((v_n)\) in a Banach space \(X\) is a Schauder basis if each \(x\in X\) has a unique norm-convergent expansion \(x=\sum_n v_n^*(x)v_n\). The basis is unconditional if each expansion converges to \(x\) under every permutation of its terms. It is shrinking if the coefficient functionals \((v_n^*)\) form a Schauder basis of \(X^*\).
\end{definition}

\begin{proposition}[{\cite[pp.~662--663]{HudzikYe1990}, \cite[Theorem~1.1, p.~220]{Saejung2002}}]\label{thm:heart}
Let \(\Phi\) be a Musielak--Orlicz function.
\begin{enumerate}
\item The heart \(h_\Phi\) is the closure of \(c_{00}\) in \(\ell_\Phi\). Equivalently, \(x\in h_\Phi\) if and only if \(x\in\ell_\Phi\) and \(\|Q_Nx\|_\Phi\to0\).
\item One has \(h_\Phi=\ell_\Phi\) if and only if \(\Phi\in\delta_2\). In this case \(P_Nx\to x\) for every \(x\in\ell_\Phi\), and the coordinate vectors form an unconditional Schauder basis.
\end{enumerate}
\end{proposition}

\subsection{Shifts and coefficients}\label{sec:shifts}

In terms of the shifts and multipliers, formula~\eqref{eq:T} gives \(T=M_a+RM_b+M_cL\) coordinatewise. We say that \(T\) is bounded on \(X\subseteq\ell^0\) if this formula maps all of \(X\) into \(X\) and defines a bounded operator there. This convention specifies the action even when \(c_{00}\) is not dense. Factors in a product such as \(M_cL\) need not be bounded separately on \(X\).

On \(\ell_\varphi(\omega)\), formula~\eqref{eq:coordnorms} gives \(\delta_n=1/\varphi^{-1}(1/\omega_n)\). Put \(r_n=\omega_{n+1}/\omega_n\). By monotonicity and concavity of \(\varphi^{-1}\), with \(\varphi^{-1}(0)=0\), we have
\begin{equation}\label{eq:delta-ratio}
\min\{1,r_n\}\le\frac{\delta_{n+1}}{\delta_n}\le\max\{1,r_n\}.
\end{equation}

For \(1\le p<\infty\), multiplication by \(\omega_n^{1/p}\) in each coordinate leads to the signed coefficients \(\widetilde\beta_n=b_nr_n^{1/p}\) and \(\widetilde\gamma_n=c_nr_n^{-1/p}\). The signs can affect the essential norm of the sum. The tildes refer to normalization by the power weight, which may differ from the normalization by \(\delta_n\) in~\eqref{eq:normalization-map}. Denote by \(T(\Omega)\) the coordinate map given by the matrix
\begin{equation}\label{eq:Omega-matrix}
\Omega=\begin{pmatrix}
a_1&\widetilde\gamma_1&0&0&\cdots\\
\widetilde\beta_1&a_2&\widetilde\gamma_2&0&\cdots\\
0&\widetilde\beta_2&a_3&\widetilde\gamma_3&\cdots\\
0&0&\widetilde\beta_3&a_4&\ddots\\
\vdots&\vdots&\vdots&\ddots&\ddots
\end{pmatrix}.
\end{equation}

Thus \(T(\Omega)=M_a+RM_{\widetilde\beta}+M_{\widetilde\gamma}L\). The map \(V_{p,\omega}x=(\omega_n^{1/p}x_n)_n\) is a surjective linear isometry from \(\ell_p(\omega)\) onto \(\ell_p\), and \(V_{p,\omega}TV_{p,\omega}^{-1}=T(\Omega)\) coordinatewise.

\subsection{Compactness and the essential norm}

\begin{definition}[{\cite{Brezis2011,Ramos2025}}]
Let \(X,Y\) be Banach spaces. Denote by \(\mathcal L(X,Y)\) the space of bounded linear operators with norm \(\|S\|_{X\to Y}=\sup_{x\in B_X}\|Sx\|_Y\). An operator \(K\in\mathcal L(X,Y)\) is compact if \(\overline{K(B_X)}\) is compact in \(Y\). We write \(\mathcal K(X,Y)\) for these operators. For \(S\in\mathcal L(X,Y)\), its essential norm is \(\essnorm{S}^{X\to Y}=\inf_{K\in\mathcal K(X,Y)}\|S-K\|_{X\to Y}\).
\end{definition}

The superscript specifies the spaces and is omitted when they are clear. Compact operators form a closed operator ideal containing the finite-rank operators~\cite{Brezis2011}. Compact perturbations and conjugation by surjective linear isometries preserve the essential norm.

The next lemma is the special case of the necessity part of Quevedo-Enciso, Ramos-Fern\'andez and Salas-Brown~\cite[Theorem~4.1]{Quevedo2026} obtained by taking the normalized unit vectors. Their argument applies directly over \(\R\). Indeed, \((\widehat e_n)\) is bounded and converges coordinatewise to zero. Each row of \(T\) has finite support, so \(T\) preserves coordinatewise convergence to zero. The Fatou property of \(\ell_\Phi\) is recalled in Section~\ref{sec:dual}.

\begin{lemma}[{\cite{Quevedo2026}}]\label{lem:column}
If the tridiagonal matrix \(T\) defines a compact operator on \(\ell_\Phi\), then \(\|T\widehat e_n\|_\Phi\to0\).
\end{lemma}

The next lemma is the special case \(T=T'=S\) of Proposition~3.14 in the authors' version of the paper by Al Alam et al.~\cite{AlAlamEtAl2018}. The argument uses only finite-rank approximation and uniform convergence of the tail projections to zero on compact sets, and thus applies over \(\R\). Under \(\delta_2\), Proposition~\ref{thm:heart} and the ideal property give a coordinate basis of \(\ell_\Phi\) with contractive tail projections \(Q_N\).

\begin{lemma}[{\cite{AlAlamEtAl2018}}]\label{cor:operator-tails}
Let \(X\) be a Banach space and \(\Phi\in\delta_2\). For every \(S\in\mathcal L(X,\ell_\Phi)\) one has \(\essnorm{S}=\lim_N\|Q_NS\|\).
\end{lemma}

For \(X=\ell_\Phi\), the corresponding compression formula is \(\essnorm{S}=\lim_N\|Q_NSQ_N\|\). Here \(S-Q_NSQ_N\) has finite rank and \(\essnorm{S}\le\|Q_NSQ_N\|\le\|Q_NS\|\).

\Needspace{10\baselineskip}
\section{Main results}\label{sec:main}
\subsection{Bounded adjacent weight ratios}

We use the ratio bounds \(\sigma^\pm\) and their tail limits \(\sigma_\infty^\pm\) from Section~\ref{sec:prelim}.

\begin{theorem}\label{prop:ratio}
Let \(\varphi\) be an Orlicz function and let \(\omega\) be a positive weight with \(\sigma^+,\sigma^-<\infty\). For \(T\) given by~\eqref{eq:T} on \(\ell_\varphi(\omega)\), the following assertions hold.
\begin{enumerate}
\item The shifts \(R\) and \(L\) are bounded, with \(\|R\|\le\sigma^+\) and \(\|L\|\le\sigma^-\).
\item \(T\) is bounded if and only if \(a,b,c\in\ell_\infty\). In this case
\[
\|T\|\le\|a\|_\infty+\sigma^+\|b\|_\infty+\sigma^-\|c\|_\infty.
\]

\item \(T\) is compact if and only if \(a,b,c\in c_0\).
\item If \(T\) is bounded, then
\begin{equation}\label{eq:ratio-essential}
\max\left\{a^*,\frac{b^*}{\sigma_\infty^-},\frac{c^*}{\sigma_\infty^+}\right\}
\le\essnorm{T}\le a^*+\sigma_\infty^+b^*+\sigma_\infty^-c^*.
\end{equation}

In particular, for \(S=a^*+b^*+c^*\),
\begin{equation}\label{eq:ratio-sum}
\frac{S}{1+\sigma_\infty^++\sigma_\infty^-}\le\essnorm{T}
\le\max\{\sigma_\infty^+,\sigma_\infty^-\}S.
\end{equation}

For every prescribed pair of finite values \(\sigma_\infty^+,\sigma_\infty^-\ge1\), both constants in~\eqref{eq:ratio-sum} are optimal uniformly over all Orlicz functions, weights with those limiting values and bounded tridiagonal operators.
\end{enumerate}
\end{theorem}

Theorem~\ref{prop:ratio} requires no doubling condition. Example~\ref{ex:fail} illustrates the role of the assumption on the ratios.

\subsection{Power behaviour at zero and equality of essential norms}

The second theorem uses the signed coefficients \(\widetilde\beta_n=b_nr_n^{1/p}\) and \(\widetilde\gamma_n=c_nr_n^{-1/p}\) of~\eqref{eq:Omega-matrix}. The ratios \(r_n\) may be unbounded or arbitrarily close to zero.

\begin{theorem}\label{prop:power}
Let \(\omega\) be a weight with \(\omega_n\to\infty\) and let \(\varphi\) be an Orlicz function such that \(\varphi(t)\sim\kappa t^p\) as \(t\downarrow0\), where \(1\le p<\infty\) and \(0<\kappa<\infty\). Let \(T\) be the tridiagonal matrix~\eqref{eq:T}.
\begin{enumerate}
\item The family \(\Phi^\omega\) belongs to \(\delta_2\), and \(\ell_\varphi(\omega)=\ell_p(\omega)\) as sets with equivalent norms. Every bounded linear operator on this common space has the same essential norm with respect to the two norms.
\item \(T\) is bounded on \(\ell_\varphi(\omega)\) if and only if \(a,\widetilde\beta,\widetilde\gamma\in\ell_\infty\).
\item \(T\) is compact on \(\ell_\varphi(\omega)\) if and only if \(a,\widetilde\beta,\widetilde\gamma\in c_0\).
\item If \(T\) is bounded, then
\begin{equation}\label{eq:transference}
\essnorm{T}^{\ell_\varphi(\omega)\to\ell_\varphi(\omega)}
=\essnorm{T}^{\ell_p(\omega)\to\ell_p(\omega)}
=\essnorm{T(\Omega)}^{\ell_p\to\ell_p}.
\end{equation}

In particular,
\begin{equation}\label{eq:power-bounds}
\max\{a^*,\widetilde\beta^*,\widetilde\gamma^*\}\le\essnorm{T}
\le a^*+\widetilde\beta^*+\widetilde\gamma^*.
\end{equation}
\end{enumerate}
\end{theorem}

Part~\textnormal{(i)} uses a uniform comparison on tails. Equivalence of norms alone would yield only two-sided estimates.

\section{Auxiliary results}\label{sec:aux}

\subsection{Doubling conditions for weighted Orlicz spaces}

\begin{lemma}\label{lem:external-delta2}
Let \(\varphi\) be an Orlicz function, let \(\omega\) be a positive weight, and put \(w=\inf_n\omega_n\).
\begin{enumerate}
\item If \(w>0\), every \(x\in B_{\ell_\varphi(\omega)}\) satisfies \(|x_n|\le\varphi^{-1}(1/w)\) for all \(n\). Hence two Orlicz functions that agree on \([0,\varphi^{-1}(1/w)]\) generate the same space \(\ell_\varphi(\omega)\), isometrically.
\item If \(w>0\) and \(\varphi\in\Delta_2(0)\), then \(\Phi^\omega\in\delta_2\) with \(\varepsilon_n=0\).
\item If \(w>0\) and \(\sup_n r_n<\infty\), then \(\Phi^\omega\in\delta_2\) if and only if \(\varphi\in\Delta_2(0)\).
\item If \(\sum_n\omega_n<\infty\) and \(\varphi(2t)\le K\varphi(t)\) for all \(t\ge t_0\), then \(\Phi^\omega\in\delta_2\) with \(\varepsilon_n=\omega_n\varphi(2t_0)\).
\end{enumerate}
\end{lemma}

\begin{proof}
\textnormal{(i)} Put \(a=\varphi^{-1}(1/w)\). By Proposition~\ref{prop:unit-ball}, \(x\in B_{\ell_\varphi(\omega)}\) implies \(\omega_n\varphi(|x_n|)\le1\) for each \(n\), so \(\varphi(|x_n|)\le1/w\) and \(|x_n|\le a\). If a second Orlicz function agrees with \(\varphi\) on \([0,a]\), it has the same value \(1/w\) at \(a\), so its unit ball has the same coordinate bound. The two modulars agree on sequences with all coordinates in \([-a,a]\), and hence the two unit balls coincide. Scaling the common unit ball gives the same space and the same Luxemburg norm.

\textnormal{(ii)} Choose \(K,t_0>0\) such that \(\varphi(2t)\le K\varphi(t)\) on \([0,t_0]\). Set \(\eta=w\varphi(t_0)\). If \(\omega_n\varphi(t)\le\eta\), then \(\varphi(t)\le\varphi(t_0)\) and thus \(t\le t_0\). Multiplying the doubling inequality by \(\omega_n\) gives~\eqref{eq:delta2} with \(\varepsilon_n=0\).

\textnormal{(iii)} Sufficiency follows from~\textnormal{(ii)}. Conversely, assume \(\Phi^\omega\in\delta_2\) with data \(K,\eta,(\varepsilon_n)\). If \(W=\sup_n\omega_n<\infty\), fix \(t\ge0\) with \(W\varphi(t)\le\eta\). For every \(n\) we have \(\varphi(2t)\le K\varphi(t)+\varepsilon_n/w\). Letting \(n\to\infty\) proves \(\Delta_2(0)\).

In the unbounded case, set \(M=\sup_n r_n<\infty\). Fix \(t>0\) such that \(\omega_1\varphi(t)\le\eta\), and let \(n\) be the least index with \(\omega_{n+1}\varphi(t)>\eta\). Such an index exists because the weights are unbounded and \(\varphi(t)>0\). By the choice of \(t\) and the minimality of \(n\), \(\omega_n\varphi(t)\le\eta\). Consequently, \(\eta/M<\omega_n\varphi(t)\le\eta\), and~\eqref{eq:delta2} yields \(\varphi(2t)\le K\varphi(t)+\frac{\varepsilon_n}{\omega_n} \le(K+\frac{M\|\varepsilon\|_1}{\eta})\varphi(t)\).

This holds for every \(0<t\le\varphi^{-1}(\eta/\omega_1)\), so \(\varphi\in\Delta_2(0)\).

\textnormal{(iv)} For the doubling criterion with summable weights, see the proof of~\cite[Theorem~5.1]{Kaminska2002}. The explicit error \(\omega_n\varphi(2t_0)\) in our formulation covers the range \(0\le t<t_0\) by monotonicity. No error is needed for \(t\ge t_0\).
\end{proof}

\begin{remark}\label{rem:external-delta2}
When \(\omega_n\to0\), the cutoff \(\tau_n=\varphi^{-1}(\eta/\omega_n)\) in~\eqref{eq:delta2} tends to infinity for every \(\eta>0\). The pair \(\varphi(t)=e^{t^2}-1\), \(\omega_n=2^{-n}\) occurs in the example following Corollary~2.8 of~\cite{PavlovZlatanov2026}. We check the family condition directly. We have \(\varphi\in\Delta_2(0)\) and \(\omega_n\varphi(\tau_n)=\eta\). Direct calculation gives \(\omega_n\varphi(2\tau_n)=2^{-n}[(1+\eta 2^n)^4-1]\ge\eta^4 2^{3n}\).

Thus~\eqref{eq:delta2} would force \(\varepsilon_n\ge\eta^42^{3n}-K\eta\), which contradicts summability. For the same \(\varphi\) and \(\omega_n=2^n\), Lemma~\ref{lem:external-delta2}~\textnormal{(ii)} gives \(\Phi^\omega\in\delta_2\).

If \(w=\inf_n\omega_n>0\) and \(\varphi\in\Delta_2(0)\), the affine extension of \(\varphi|_{[0,a]}\) beyond \(a=\varphi^{-1}(1/w)\) with slope given by the right derivative \(\varphi'_+(a)\) yields an Orlicz function \(\psi\) with \(\ell_\varphi(\omega)=\ell_\psi(\omega)\) isometrically by Lemma~\ref{lem:external-delta2}~\textnormal{(i)}. The extension is globally doubling because it agrees with \(\varphi\) near zero and its doubling ratio tends to \(2\) at infinity.

If \(w>0\), \(\Phi^\omega\in\delta_2\), and \(\varphi\notin\Delta_2(0)\), then Lemma~\ref{lem:external-delta2}~\textnormal{(iii)} forces \(\sup_n r_n=\infty\) and hence \(\sup_n\omega_n=\infty\), as in Example~\ref{ex:rescue}. Example~\ref{ex:nonglobal} shows that \(\Phi^\omega\in\delta_2\) with \(\varphi\notin\Delta_2(0)\) can also occur for weights decreasing to zero.

For the summable weight \(\omega_n=2^{-n}\), we have \(\sum_{k>n}\omega_k/\omega_n=1\). In this case Fuentes and Hern\'andez~\cite[Theorem~3]{Fuentes1988} show that \(\ell_\varphi(\omega)=h_{\Phi^\omega}\) is equivalent to \(\Delta_2\) at infinity. In particular, the sufficient condition in Lemma~\ref{lem:external-delta2}~\textnormal{(iv)} is also necessary for this weight.

\end{remark}

\subsection{Coefficient criteria under bounded-shift assumptions}\label{sec:coeff}

Example~\ref{ex:log} will use a criterion based on the shifts in normalized coordinates. The condition \(\Phi\in\delta_2\) alone does not ensure boundedness of the shifts on the normalized space \(\ell_{\widehat\Phi}\) of~\eqref{eq:normalization-map}. We recall the example of Pavlov and Zlatanov~\cite[Example~7.8]{PavlovZlatanov2026}. Take \(\varphi_{2k-1}(t)=t^2\) and \(\varphi_{2k}(t)=t^4\). The family is normalized and satisfies \(\varphi_n(2t)\le16\varphi_n(t)\) for all \(n,t\). For finitely supported vectors on even positions, either shift changes the norm from the \(\ell_4\) norm to the \(\ell_2\) norm. For a block of \(m\) ones in even positions the ratio of the output norm to the input norm is \(m^{1/4}\).

\begin{proposition}\label{thm:adjacent}
Suppose the shifts \(R,L\) on \(\ell_{\widehat\Phi}\) are bounded with norms \(C_R,C_L\), respectively. For the matrix \(T\) in~\eqref{eq:T} on \(\ell_\Phi\), put \(\widehat b_n=b_n\delta_{n+1}/\delta_n\) and \(\widehat c_n=c_n\delta_n/\delta_{n+1}\).
\begin{enumerate}
\item \(T\) is bounded if and only if \(a,\widehat b,\widehat c\in\ell_\infty\).
\item \(T\) is compact if and only if \(a,\widehat b,\widehat c\in c_0\).
\item If \(T\) is bounded, then
\begin{equation}\label{eq:adjacent-essential}
\max\{a^*,\widehat b^*,\widehat c^*\}
\le\essnorm{T}\le\lim_{N\to\infty}\|Q_NT\|
\le a^*+C_R\widehat b^*+C_L\widehat c^*.
\end{equation}

If \(\Phi\in\delta_2\), then \(\essnorm{T}=\lim_N\|Q_NT\|\).
\end{enumerate}
\end{proposition}

\begin{proof}
Write \(Y=\ell_{\widehat\Phi}\) and \(A=UTU^{-1}=M_a+RM_{\widehat b}+M_{\widehat c}L\). Since \(\|M_d\|\le\|d\|_\infty\), bounded coefficients \(a,\widehat b,\widehat c\) give a bounded operator. Conversely, the vectors \(e_n\) have norm one in \(Y\), and every coordinate evaluation has norm one. Testing \(A\) on \(e_n\) and \(e_{n+1}\) gives \(\max\{|a_n|,|\widehat b_n|,|\widehat c_n|\}\le\|A\|\).

We claim that \((Ke_n)_n\to0\) for every compact \(K:Y\to Y\). Otherwise, for some \(\varepsilon>0\) and strictly increasing \(n_j\), we may assume that \(|(Ke_{n_j})_{n_j}|\ge\varepsilon\) and \(Ke_{n_j}\to y\) in norm. Then \(|y_{n_j}|\ge\varepsilon/2\) for all sufficiently large \(j\). Discard the remaining indices. Every finite signed sum of the corresponding vectors \(e_{n_j}\) is dominated in modulus by \(2|y|/\varepsilon\). Choosing signs for each \(f\in Y^*\) gives \(\sum_{j=1}^m |f(e_{n_j})| \le (2/\varepsilon)\|f\|\,\|y\|_Y\) for every \(m\ge1\).

Hence \(e_{n_j}\rightharpoonup0\) and \(Ke_{n_j}\rightharpoonup0\), contradicting \(y\ne0\). Since \(LK\) and \(KR\) are compact, the claim also gives \((Ke_n)_{n+1}\to0\) and \((Ke_{n+1})_n\to0\). Testing \(A-K\) on the same two coordinate vectors now yields \(\|A-K\|\ge\limsup_{n\to\infty} \max\{|a_n|,|\widehat b_n|,|\widehat c_n|\}\).

Taking the infimum over \(K\) proves the lower bound without any doubling assumption. The norms \(\|Q_NT\|\) decrease and dominate \(\essnorm{T}\) since \(P_NT\) has finite rank. Since \(U\) commutes with the projections, \(\|Q_NT\|=\|Q_NA\|\). Estimating the three diagonals separately for \(N\ge1\) gives
\[
\|Q_NA\|\le\sup_{n>N}|a_n|+C_R\sup_{n\ge N}|\widehat b_n|+C_L\sup_{n>N}|\widehat c_n|.
\]

The index \(n=N\) occurs for \(\widehat b\) because the forward shift sends it to \(N+1\). Passing to the limit proves~\eqref{eq:adjacent-essential}. Under \(\delta_2\) the equality follows from Lemma~\ref{cor:operator-tails}. Finally, the two bounds and closedness of the compact operators give~\textnormal{(ii)}.
\end{proof}

\Needspace{11\baselineskip}
\begin{lemma}\label{lem:neighbor}
Let \(\widehat\Phi=(\widehat\varphi_n)_n\) be the normalized Musielak--Orlicz function, and let \(C_0\ge1\). Consider the inequalities
\begin{equation}\label{eq:neighbor}
\widehat\varphi_{n+1}(t/C_0)\le\widehat\varphi_n(t),\qquad
\widehat\varphi_n(t/C_0)\le\widehat\varphi_{n+1}(t)
\quad(0\le t\le1).
\end{equation}
\begin{enumerate}
\item If~\eqref{eq:neighbor} holds for every \(n\ge1\), then the ordinary shifts on \(\ell_{\widehat\Phi}\) are bounded with \(\|R\|,\|L\|\le C_0\).
\item If~\eqref{eq:neighbor} holds for every \(n\ge n_0\), where \(n_0\in\N\), then the shifts are bounded and \(C_R,C_L\) may be replaced by \(C_0\) in the essential-norm upper bound of Proposition~\ref{thm:adjacent}.
\end{enumerate}
\end{lemma}

\begin{proof}
Elements of \(B_{\ell_{\widehat\Phi}}\) have coordinates of modulus at most one. Summing~\eqref{eq:neighbor} over the coordinates of an element of this ball gives the two shift bounds. If the inequalities hold only for \(n\ge n_0\), the omitted coordinates give finite-rank pieces. For \(N\ge n_0\), the two shifted terms in \(Q_NA\) involve only pairs \((n,n+1)\) with \(n\ge n_0\). Summing~\eqref{eq:neighbor} over these pairs bounds each restricted shift by \(C_0\). This proves the assertion by the last estimate in the proof of Proposition~\ref{thm:adjacent}.
\end{proof}

\section{Proofs of the main results}\label{sec:proofs}

\begin{proof}[Proof of Theorem~\ref{prop:ratio}]
For \(\sigma\ge1\), convexity gives \(\varphi(t/\sigma)\le\varphi(t)/\sigma\). Write \(X=\ell_\varphi(\omega)\). For \(x\in B_X\), we have
\[
\sum_{n>N}\omega_{n+1}\varphi\left(\frac{x_n}{\sigma_N^+}\right)
\le \sum_{n>N}\frac{\omega_{n+1}}{\sigma_N^+}\varphi(x_n)
\le\sum_{n>N}\omega_n\varphi(x_n)\le1.
\]

The same calculation with \(\omega_n/\sigma_N^-\le\omega_{n+1}\) gives the corresponding bound for \(L\). Thus
\begin{equation}\label{eq:tail-shifts}
\|RQ_N\|\le\sigma_N^+,\qquad \|LQ_{N+1}\|\le\sigma_N^- .
\end{equation}

Taking \(N=0\) and using \(LQ_1=L\) proves~\textnormal{(i)}. For~\textnormal{(ii)}, suppose \(a,b,c\in\ell_\infty\). The norm estimate follows from \(T=M_a+RM_b+M_cL\) and~\textnormal{(i)}. Conversely, let \(T\) be bounded. By~\eqref{eq:coordnorms} and~\eqref{eq:delta-ratio}, testing on \(\widehat e_n\) gives \(|a_n|\le\|T\|\) and \(|b_n|\le\sigma^-\|T\|\). Testing on \(\widehat e_{n+1}\) gives \(|c_n|\le\sigma^+\|T\|\).

This proves the converse in~\textnormal{(ii)}. For compact \(T\), Lemma~\ref{lem:column} gives \(\|T\widehat e_n\|_X\to0\). Since \(|a_n|\) and \(|b_n|/\sigma^-\) are bounded by \(\|T\widehat e_n\|_X\), while \(|c_n|/\sigma^+\le\|T\widehat e_{n+1}\|_X\), we obtain \(a,b,c\in c_0\). Conversely, if all three sequences tend to zero, truncating them gives finite-rank operators converging to \(T\) in norm by~\textnormal{(ii)}. This proves~\textnormal{(iii)}.

For~\textnormal{(iv)}, the difference between \(T\) and \(M_{a_{>N}}+RM_{b_{>N}}+M_{c_{>N}}L\) has finite rank. By~\eqref{eq:tail-shifts} the norm of the latter operator is at most
\[
\|a_{>N}\|_\infty+\sigma_N^+\|b_{>N}\|_\infty+\sigma_N^-\|c_{>N}\|_\infty.
\]

Letting \(N\to\infty\) gives the upper estimate.

To prove the lower estimate, we use the following observation. If \(\|Tx\|_X\ge d\|x\|_X\) on an infinite-dimensional closed subspace \(E\), then \(\essnorm{T}\ge d\). Indeed, no compact operator \(K\) is bounded below on \(E\), so there are unit vectors in \(E\) with \(\|Kx\|_X\) arbitrarily small. The reverse triangle inequality gives \(\|T-K\|\ge d\).

Fix \(N\ge0\). For \(0<t<b^*\), choose an infinite set \(A\subseteq\{n>N:|b_n|>t\}\) whose successive elements differ by at least three. Write \(A+1=\{n+1:n\in A\}\). For every \(x\) supported on \(A\) we have \(P_{A+1}Tx=RM_bx\), and hence \(LP_{A+1}Tx=M_bx\). The support of \(P_{A+1}Tx\) lies beyond \(N+1\). By~\eqref{eq:tail-shifts},
\[
t\|x\|_X\le\|M_bx\|_X=\|LP_{A+1}Tx\|_X\le\sigma_N^-\|Tx\|_X.
\]

The range of \(P_A\) is closed and infinite dimensional. It follows that \(\essnorm{T}\ge t/\sigma_N^-\). Letting \(t\uparrow b^*\) and \(N\to\infty\) gives \(\essnorm{T}\ge b^*/\sigma_\infty^-\).

For \(0<t<c^*\), choose \(A\subseteq\{n>N:|c_n|>t\}\) with the same separation. If \(x\) is supported on \(A+1\), then \(P_ATx=M_cLx\) and \((RP_ATx)_{n+1}=c_nx_{n+1}\) for \(n\in A\). Thus \(t\|x\|_X\le\|RP_ATx\|_X\le\sigma_N^+\|Tx\|_X\), giving \(\essnorm{T}\ge c^*/\sigma_\infty^+\). For \(0<t<a^*\) take \(A\subseteq\{n:|a_n|>t\}\) as above. On the range of \(P_A\) we have \(P_ATx=M_ax\), whence \(\essnorm{T}\ge a^*\). A zero limit superior gives the corresponding inequality immediately.

This proves~\eqref{eq:ratio-essential}. Summing the inequalities \(a^*\le\essnorm{T}\), \(b^*\le\sigma_\infty^-\essnorm{T}\) and \(c^*\le\sigma_\infty^+\essnorm{T}\) gives the lower bound in~\eqref{eq:ratio-sum}. Its upper bound follows from~\eqref{eq:ratio-essential}. Example~\ref{rem:sharp} proves optimality for every prescribed pair of limiting ratios.
\end{proof}

\begin{proof}[Proof of Theorem~\ref{prop:power}]
Put \(X=\ell_\varphi(\omega)\) and \(Y=\ell_p(\omega)\). Since \(\varphi(2t)/\varphi(t)\to 2^p\) as \(t\downarrow0\) and \(\inf_n\omega_n>0\), Lemma~\ref{lem:external-delta2}~\textnormal{(ii)} gives \(\Phi^\omega\in\delta_2\).

Fix \(0<\varepsilon<1\). Choose \(t_0>0\) so that \((1-\varepsilon)\kappa t^p\le\varphi(t)\le(1+\varepsilon)\kappa t^p\) for \(0\le t\le t_0\). Put \(c_\pm=(\kappa(1\pm\varepsilon))^{1/p}\). Since \(\omega_n\to\infty\), choose \(N_0\) such that both \(\varphi^{-1}(1/\omega_n)\) and \(1/(c_+\omega_n^{1/p})\) are at most \(t_0\) for \(n>N_0\). For every \(N\ge N_0\) and every \(z\) supported beyond \(N\),
\begin{equation}\label{eq:tail-equivalence}
c_-\|z\|_{p,\omega}\le\|z\|_{\Phi^\omega}\le c_+\|z\|_{p,\omega}.
\end{equation}

Indeed, if \(\|z\|_{\Phi^\omega}\le1\), then~\eqref{eq:coordnorms} gives \(|z_n|\le t_0\) for all \(n\). Summing the lower power bound yields \(c_-^p\sum_n\omega_n|z_n|^p\le1\). Conversely, if \(c_+\|z\|_{p,\omega}\le1\), then again \(|z_n|\le t_0\) for all \(n\), and summing the upper power bound gives \(\widetilde{\Phi^\omega}(z)\le1\). Homogeneity proves~\eqref{eq:tail-equivalence}. Adding the finite-dimensional space of the first \(N\) coordinates proves equality of the spaces and equivalence of the norms.

Boundedness and compactness are invariant under equivalent norms. The map \(V_{p,\omega}\) therefore reduces~\textnormal{(ii)} and~\textnormal{(iii)} to the matrix~\eqref{eq:Omega-matrix} on \(\ell_p\). Apply Theorem~\ref{prop:ratio}~\textnormal{(ii)} and~\textnormal{(iii)} with unit weights.

To finish~\textnormal{(i)} and prove~\textnormal{(iv)}, let \(S\) be any bounded operator on the common space in~\textnormal{(i)}. Write \(S_N=Q_NSQ_N\). In either operator norm it suffices to test \(S_N\) on vectors supported beyond \(N\), since \(Q_N\) is a contraction. The same support restriction holds for its image. Applying~\eqref{eq:tail-equivalence} to both vectors gives \(\frac{c_-}{c_+}\|S_N\|_{Y\to Y} \le\|S_N\|_{X\to X} \le\frac{c_+}{c_-}\|S_N\|_{Y\to Y}\).

Both families \(\Phi^\omega\) and \((\omega_n|\cdot|^p)_n\) satisfy \(\delta_2\). By Lemma~\ref{cor:operator-tails}, first letting \(N\to\infty\) and then \(\varepsilon\downarrow0\) gives \(\essnorm{S}^{X\to X}=\essnorm{S}^{Y\to Y}\). Taking \(S=T\) and conjugating by \(V_{p,\omega}\) proves~\eqref{eq:transference}. Finally, applying~\eqref{eq:ratio-essential} to \(T(\Omega)\) on \(\ell_p\) gives~\eqref{eq:power-bounds}.
\end{proof}

\section{Applications to shifts and limiting coefficients}\label{sec:applications}
\subsection{Adjacent weight ratios and compact shifts}

If \(r_n\to1\), as for \(\omega_n=n^\alpha\) with \(\alpha\in\R\), \(e^{\sqrt n}\) or \(\log(n+1)\), then \(\sigma^\pm_\infty=1\) and~\eqref{eq:ratio-essential} gives \(\max\{a^*,b^*,c^*\}\le\essnorm{T}\le a^*+b^*+c^*\) for bounded \(T\). If \(1\le r_n\le2\) eventually, the corresponding bounds are \(\max\{a^*,b^*,c^*/2\}\le\essnorm{T}\le a^*+2b^*+c^*\). The opposite direction of the ratios occurs in~\cite[Theorems~6 and~7]{Ramos2025}.

\begin{corollary}\label{cor:external}
Let \(\varphi\) be an Orlicz function. Suppose that a positive weight \(\omega\) satisfies, for some \(n_0\in\N\),
\begin{equation}\label{eq:weight}
1\le\frac{\omega_n}{\omega_{n+1}}\le2\qquad(n\ge n_0).
\end{equation}

For \(T\) on \(\ell_\varphi(\omega)\) the following assertions hold.
\begin{enumerate}
\item \(T\) is bounded if and only if \(a,b,c\in\ell_\infty\).
\item \(T\) is compact if and only if \(a,b,c\in c_0\).
\item If \(T\) is bounded, then
\begin{equation}\label{eq:original7}
\max\{a^*,b^*/2,c^*\}\le\essnorm{T}\le a^*+b^*+2c^*.
\end{equation}

Consequently, \(\tfrac14(a^*+b^*+c^*)\le\essnorm{T}\le2(a^*+b^*+c^*)\), and both constants are optimal.
\end{enumerate}
\end{corollary}

\begin{proof}
Condition~\eqref{eq:weight} gives \(\sigma_\infty^+=1\) and \(\sigma_\infty^-\le2\). A finite number of exceptional ratios does not affect either limit. The result follows from Theorem~\ref{prop:ratio}, with optimality at \((\sigma_\infty^+,\sigma_\infty^-)=(1,2)\).
\end{proof}

The backward shift is the composition operator \(C_\tau x=x\circ\tau\) for \(\tau(n)=n+1\) on the atomic measure space with \(\mu(\{n\})=\omega_n\). Its ratios \(\rho_j=\mu(\tau^{-1}(\{j\}))/\omega_j\) satisfy \(\rho_1=0\) and \(\rho_{n+1}=r_n^{-1}\). Part~\textnormal{(i)} below is the specialization of the necessary condition of Cui, Hudzik, Kumar and Maligranda~\cite[Theorem~3.2]{Cui2004}. Their Theorem~3.3 gives sufficiency under global doubling. We give the short argument for local doubling at zero to specify where the growth condition enters. Example~\ref{ex:nonglobal} examines the alternative hypothesis in that theorem.

\Needspace{6\baselineskip}
\begin{corollary}\label{prop:compactL}
Let \(\varphi\) be an Orlicz function, let \(\omega\) be a positive weight and consider the backward shift \(L\) on \(\ell_\varphi(\omega)\).
\begin{enumerate}
\item If \(L\) is compact, then \(r_n\to\infty\).
\item If \(\varphi\in\Delta_2(0)\), then \(L\) is compact if and only if \(r_n\to\infty\).
\item Under the assumptions of Theorem~\ref{prop:power}, \(L\) is bounded if and only if \(\sup_n r_n^{-1}<\infty\). In this case \(\essnorm{L}=\limsup_n r_n^{-1/p}\).
\end{enumerate}
\end{corollary}

\begin{proof}
For~\textnormal{(i)}, compactness gives \(\|L\widehat e_{n+1}\|\to0\) by Lemma~\ref{lem:column}. By~\eqref{eq:delta-ratio},
\[
\|L\widehat e_{n+1}\|=\delta_n/\delta_{n+1}\ge\min\{1,1/r_n\},
\]
so \(r_n\to\infty\).

For sufficiency in~\textnormal{(ii)}, let \(K,t_0\) be as in Definition~\ref{def:delta-zero} and fix \(m\in\N\). Since \(r_n\to\infty\), we have \(\omega_n\to\infty\) and \(s_n=\varphi^{-1}(1/\omega_n)\to0\). Choose \(N\) so large that \(2^m s_{n+1}\le t_0\) and \(r_n\ge K^m\) for \(n>N\). For \(\|x\|_{\Phi^\omega}\le1\) we have \(|x_{n+1}|\le s_{n+1}\). Iterating the local doubling inequality gives
\[
\sum_{n>N}\omega_n\varphi(2^m x_{n+1})
\le K^m\sum_{n>N}\omega_n\varphi(x_{n+1})
\le\sum_{n>N}\omega_{n+1}\varphi(x_{n+1})\le1.
\]

Thus \(\|Q_NL\|\le2^{-m}\). Since \(P_NL\) has finite rank, \(L\) is compact. Part~\textnormal{(iii)} follows from Theorem~\ref{prop:power} with \(a=b=0\) and \(c_n=1\).
\end{proof}

Whenever \(L\) is compact and \(c\in\ell_\infty\), the operator \(M_cL\) is compact. Under these assumptions, for bounded \(T\) we obtain \(\essnorm{T}=\essnorm{M_a+RM_b}\).

\subsection{Exact essential norms for limiting coefficients}

\begin{corollary}\label{cor:toeplitz}
Under the assumptions of Theorem~\ref{prop:power}, suppose that \(a_n\to\alpha\), \(\widetilde\beta_n\to\beta\) and \(\widetilde\gamma_n\to\gamma\), where \(\alpha,\beta,\gamma\in\R\).
\begin{enumerate}
\item One has \(\essnorm{T}=\|\alpha I+\beta R+\gamma L\|_{\ell_p\to\ell_p}\).
\item For \(p=2\), the essential norm is given by
\begin{equation}\label{eq:real-exact-norm}
\essnorm{T}=\max_{-1\le u\le1}
\sqrt{\alpha^2+(\beta-\gamma)^2+2\alpha(\beta+\gamma)u+4\beta\gamma u^2}.
\end{equation}
\item If \(\alpha,\beta,\gamma\ge0\), then \(\essnorm{T}=\alpha+\beta+\gamma\) for every \(1\le p<\infty\). Thus equality holds in the upper bound of~\eqref{eq:power-bounds}.
\end{enumerate}
\end{corollary}

\begin{proof}
Let \(T_0=\alpha I+\beta R+\gamma L\) on the real space \(\ell_p\). By Theorem~\ref{prop:ratio}~\textnormal{(iii)} with unit weights, \(T(\Omega)-T_0\) is compact. Hence~\eqref{eq:transference} gives \(\essnorm{T}=\essnorm{T_0}\).

For \(N\ge1\) we have \(Q_NT_0R^N=R^NT_0\). Indeed, the only term of \(T_0R^Nx\) in the first \(N\) coordinates is \(\gamma x_1e_N\). Since \(R^N\) is an isometry and \(Q_N\) is a contraction,
\[
\|T_0\|=\|R^NT_0\|=\|Q_NT_0R^N\|\le\|Q_NT_0\|\le\|T_0\|.
\]

Lemma~\ref{cor:operator-tails} on \(\ell_p\) now gives \(\essnorm{T_0}=\|T_0\|\), proving~\textnormal{(i)} for all \(1\le p<\infty\).

For~\textnormal{(ii)}, let \(q(u)\) denote the polynomial under the square root in~\eqref{eq:real-exact-norm}. We use the identity
\[
q(\cos\theta)=\bigl(\alpha+(\beta+\gamma)\cos\theta\bigr)^2
                  +(\beta-\gamma)^2\sin^2\theta.
\]

For each finitely supported real sequence \(z\) on \(\mathbb Z\), put
\[
F_z(\theta)=\sum_{k\in\mathbb Z}z_k(\cos k\theta,\sin k\theta)\in\R^2.
\]

Write \(|\cdot|\) for the Euclidean norm on \(\R^2\). The inner product of the unit vectors with indices \(j\) and \(k\) is \(\cos((j-k)\theta)\). Thus
\[
\frac{1}{2\pi}\int_0^{2\pi}|F_z(\theta)|^2\,d\theta
=\sum_{k\in\mathbb Z}z_k^2.
\]

For \(x\in c_{00}\), set \(x_k=0\) for \(k\le0\) and define \(y_k=\alpha x_k+\beta x_{k-1}+\gamma x_{k+1}\) for \(k\in\mathbb Z\). Let \(J(v_1,v_2)=(-v_2,v_1)\). The addition formulas give
\[
F_y(\theta)=\bigl(\alpha+(\beta+\gamma)\cos\theta\bigr)F_x(\theta)
            +(\beta-\gamma)\sin\theta\, JF_x(\theta).
\]

Since \(Jv\) is orthogonal to \(v\) and \(|Jv|=|v|\), we have
\(\lvert F_y(\theta)\rvert^2=q(\cos\theta)\lvert F_x(\theta)\rvert^2\).
Integration and restriction to the positive indices yield
\[
\|T_0x\|_2^2\le\sum_{k\in\mathbb Z}y_k^2
               \le\Bigl(\max_{-1\le u\le1}q(u)\Bigr)\|x\|_2^2.
\]

By density this bound holds on \(\ell_2\). For the reverse inequality fix \(\theta\in[0,\pi]\) and \(m\ge3\). Take the real vectors \(v,w\) with coordinates \(v_n=\cos(n\theta)\) and \(w_n=\sin(n\theta)\) for \(1\le n\le m\), and zero elsewhere. Then \(\|v\|_2^2+\|w\|_2^2=m\). For each \(2\le n\le m-1\), the addition formulas give \((T_0v)_n^2+(T_0w)_n^2=q(\cos\theta)\). Hence
\[
m\|T_0\|^2\ge\|T_0v\|_2^2+\|T_0w\|_2^2\ge(m-2)q(\cos\theta).
\]

Letting \(m\to\infty\) and maximizing over \(\theta\in[0,\pi]\) proves~\eqref{eq:real-exact-norm}.

For~\textnormal{(iii)}, the triangle inequality gives the upper bound \(\alpha+\beta+\gamma\). For \(m\ge3\), the unit vector \(m^{-1/p}\mathbf1_{\{1,\ldots,m\}}\) gives the lower bound \(((m-2)/m)^{1/p}(\alpha+\beta+\gamma)\) from the interior coordinates. Letting \(m\to\infty\) proves equality.
\end{proof}

\section{Weak convergence of normalized coordinates}\label{sec:weak}

Lemma~\ref{lem:column} concerns compact tridiagonal operators. We now ask when every compact operator on \(\ell_\Phi\) sends the normalized coordinate vectors to a norm-null sequence. This is equivalent to weak convergence of those vectors to zero by the compactness criterion for weakly convergent sequences~\cite[Chapter~6]{Brezis2011} and the rank-one tests \(x\mapsto f(x)e_1\).

\subsection{Duality and normalized coordinates}\label{sec:dual}

\begin{definition}[{\cite{KiwerskiTomaszewski,Zlatanov2013}}]
A Banach space \(X\subseteq\ell^0\) is a K\"othe sequence space if \(|y|\le|x|\) coordinatewise with \(x\in X\) implies \(y\in X\) and \(\|y\|_X\le\|x\|_X\), and if \(X\) contains a sequence \(u\) with \(u_n>0\) for every \(n\). Its K\"othe dual \(X^\times\) consists of all \(y\in\ell^0\) such that \(\sum_n|x_ny_n|<\infty\) for every \(x\in X\). The associate norm is \(\|y\|_{X^\times}=\sup_{x\in B_X}\sum_n|x_ny_n|\).
\end{definition}

\begin{definition}[{\cite[Section~3.1]{KTpreprint}}]
A K\"othe sequence space \(X\) has the Fatou property if for every sequence \((z^{(m)})\) in \(X\) with \(0\le z^{(m)}\uparrow z\) coordinatewise, i.e., \(0\le z^{(m)}_k\uparrow z_k\) for each \(k\in\N\), and \(\sup_m\|z^{(m)}\|_X<\infty\), one has \(z\in X\) and \(\|z^{(m)}\|_X\uparrow\|z\|_X\).
\end{definition}

The Musielak--Orlicz sequence space \(\ell_\Phi\) is a K\"othe sequence space with the Fatou property~\cite[Section~2]{LesnikTomaszewski2021}.

Each \(y\in X^\times\) defines a functional \(f_y\) on \(X\) of norm \(\|y\|_{X^\times}\)~\cite[Section~3.1]{KTpreprint}. For \(\delta_n=\|e_n\|_\Phi\), the inclusion of \(\ell_\Phi\) in \(\ell_\infty(\delta)\) is contractive by~\eqref{eq:coordnorms}. Its restriction to \(h_\Phi\) takes values in \(c_0(\delta)\), since \(\delta_n|x_n|\le\|Q_{n-1}x\|_\Phi\to0\) by Proposition~\ref{thm:heart}~\textnormal{(i)}. See also~\cite[Corollary~2.8]{PavlovZlatanov2026}.

The complementary function of \(\varphi\) is its Young conjugate
\[
\varphi^*(u)=\sup_{t\ge0}\{t|u|-\varphi(t)\}.
\]

We put \(\Phi^*=(\varphi_n^*)_n\). The conjugate of an \(N\)-function is again an \(N\)-function~\cite[pp.~83--84]{Musielak1983}. More generally, a conjugate may vanish on an interval or take the value \(+\infty\). For example, the conjugate of \(t\mapsto|t|\) is zero on \([-1,1]\) and \(+\infty\) elsewhere. The definitions of the modular, space and Luxemburg norm in Section~\ref{sec:mo-prelim} extend to these conjugates. On \(\ell_{\Phi^*}\) the Orlicz norm is \(\|y\|_{\Phi^*}^{\mathrm O}=\sup_{x\in B_{\ell_\Phi}}\sum_n|x_ny_n|\).

\begin{proposition}[{\cite[pp.~663--664, Lemma~1.1]{HudzikYe1990}, \cite[pp.~306--307]{ShiLiu2012}}]\label{thm:dual}
Let \(\Phi\) be a Musielak--Orlicz function with conjugate family \(\Phi^*\).
\begin{enumerate}
\item The coordinate pairing \(f_y(x)=\sum_nx_ny_n\) identifies both \((\ell_\Phi)^\times\) and \((h_\Phi)^*\) isometrically with \((\ell_{\Phi^*},\|\cdot\|_{\Phi^*}^{\mathrm O})\). For every \(y\in\ell_{\Phi^*}\) the series converges absolutely for all \(x\in\ell_\Phi\), and
\begin{equation}\label{eq:dualnorm}
\|y\|_{\Phi^*}\le\|y\|_{\Phi^*}^{\mathrm O}
=\|f_y\|_{(\ell_\Phi)^*}\le2\|y\|_{\Phi^*}.
\end{equation}
\item The coordinate pairing represents all of \((\ell_\Phi)^*\) if and only if \(\Phi\in\delta_2\), equivalently \(h_\Phi=\ell_\Phi\).
\item Every \(f\in(\ell_\Phi)^*\) has a unique decomposition \(f=f_y+s\), where the regular part \(f_y\) is determined by \(y=(f(e_n))_n\in\ell_{\Phi^*}\) and the singular part \(s\) vanishes on \(h_\Phi\). A nonzero singular functional \(s\) exists if and only if \(\Phi\notin\delta_2\).
\end{enumerate}
\end{proposition}

The norm in~\textnormal{(i)} is the Orlicz norm of the representing sequence. In~\textnormal{(iii)}, the norm is additive on the regular and singular parts, that is, \(\|f\|=\|f_y\|+\|s\|\)~\cite[Theorem~2.9, p.~678]{HudzikYe1990}.

For the constant family \(\Phi=(\varphi)_n\), Lemma~\ref{lem:external-delta2}~\textnormal{(iii)} gives \(\Phi\in\delta_2\) if and only if \(\varphi\in\Delta_2(0)\). This is precisely the condition for the coordinate pairing to identify \((\ell_\varphi)^*\) isometrically with \(\ell_{\varphi^*}\) equipped with the Orlicz norm~\cite[Chapter~4]{LindenstraussTzafriri1977}.

For a positive weight, conjugation gives \((\omega_n\varphi)^*(u)=\omega_n\varphi^*(u/\omega_n)\). Hence \(y\in(\ell_\varphi(\omega))^\times\) if and only if \((y_n/\omega_n)_n\in\ell_{\varphi^*}(\omega)\).

Writing \(z_n=y_n/\omega_n\), we obtain the equivalent weighted pairing
\[
f_y(x)=\sum_n\omega_nx_nz_n,
\]
with norm
\[
\sup_{x\in B_{\ell_\varphi(\omega)}}\sum_n\omega_n|x_nz_n|.
\]

It represents every bounded functional if and only if \(\Phi^\omega\in\delta_2\).

Since singular functionals vanish on \(c_{00}\), Proposition~\ref{thm:dual}~\textnormal{(iii)} shows that \(\widehat e_n\rightharpoonup0\) in \(\ell_\Phi\) if and only if \(s_ny_n\to0\) for every \(y\in\ell_{\Phi^*}\). This criterion holds even when \(h_\Phi\ne\ell_\Phi\). In the weighted pairing it reads \(\omega_ns_nz_n\to0\) for every \(z\in\ell_{\varphi^*}(\omega)\).

\begin{proposition}[{Consequence of Alherk and Hudzik~\cite[Theorem~2]{AlherkHudzik1994} and Lindenstrauss and Tzafriri~\cite[Theorem~1.b.5]{LindenstraussTzafriri1977}}]\label{prop:weak}
Suppose that \(\Phi\) and \(\Phi^*\) are Musielak--Orlicz functions and that both belong to \(\delta_2\). Then the coordinate basis of \(\ell_\Phi\) is shrinking and \(\widehat e_n\rightharpoonup0\) in \(\ell_\Phi\).
\end{proposition}

\subsection{Weights bounded away from zero}

For an \(N\)-function \(\varphi\), we write \(\varphi\in\nabla_2(0)\) if \(\varphi^*\in\Delta_2(0)\).

\begin{corollary}\label{prop:weak-increasing}
Let \(\varphi\) be an \(N\)-function in \(\Delta_2(0)\cap\nabla_2(0)\), and let \(\inf_n\omega_n>0\).
\begin{enumerate}
\item Both \(\Phi^\omega\) and \((\Phi^\omega)^*\) satisfy \(\delta_2\) with zero errors.
\item The coordinate basis of \(\ell_\varphi(\omega)\) is shrinking and \(\widehat e_n\rightharpoonup0\).
\end{enumerate}
\end{corollary}

\begin{proof}
Apply Lemma~\ref{lem:external-delta2}~\textnormal{(ii)} first to \(\varphi\) and then to \(\varphi^*\). Substituting \(t=u/\omega_n\) in the second doubling inequality gives~\eqref{eq:delta2} for \((\Phi^\omega)^*\). Proposition~\ref{prop:weak} proves~\textnormal{(ii)}.
\end{proof}

If \(\omega_n\to0\), the bound \(\omega_n\varphi^*(t)\le\eta\) allows \(t\) as large as \((\varphi^*)^{-1}(\eta/\omega_n)\to\infty\). A condition on \(\varphi^*\) near zero alone therefore gives no such conclusion. Counterexample~\ref{cex:published} illustrates this point even for a function satisfying both local conditions.

\section{Comparison with the literature}\label{sec:related}

We state the results below for real spaces and real coefficients. Theorems~\ref{lit:bi}, \ref{lit:point}, \ref{lit:decreasing}, \ref{lit:hilbert}, \ref{lit:toeplitz} and~\ref{lit:limits} are real counterparts of results formulated over \(\mathbb C\). To make the comparisons precise, we first record how the scalar field affects the norms involved.

For a real K\"othe sequence space \(X\), let \(X_{\mathbb C}\) consist of all complex sequences \(z\) with \(|z|\in X\), equipped with the norm \(\|z\|_{X_{\mathbb C}}=\||z|\|_X\). If \(A\) is bounded on \(X\), put \(A_{\mathbb C}(x+iy)=Ax+iAy\) for \(x,y\in X\). Taking real and imaginary parts is contractive, so restriction and the triangle inequality give
\[
\|A\|\le\|A_{\mathbb C}\|\le2\|A\|,\qquad
\essnorm{A}\le\essnorm{A_{\mathbb C}}\le2\essnorm{A}.
\]

Indeed, for each compact real operator \(K\), the image of the complex unit ball under \(K_{\mathbb C}\) lies in \(K(B_X)+iK(B_X)\), a relatively compact set. Applying the operator norm bound to \(A-K\) gives the upper estimate for the essential norm. Conversely, for a compact complex-linear operator \(H\) on \(X_{\mathbb C}\), the real operator \(Kx=\operatorname{Re}(Hx)\) on \(X\) is compact and \(\|A-K\|\le\|A_{\mathbb C}-H\|\). Taking the infimum over \(H\) gives the lower estimate. In particular, boundedness and compactness of a real matrix are equivalent to the corresponding properties of its complexification.

For \(X=\ell_p\), \(\ell_p(\mathbb Z)\) or \(\ell_p(\omega)\), with \(1\le p<\infty\), Maligranda and Sabourova~\cite[Theorem~1, (5)]{MaligrandaSabourova2011} give \(\|A_{\mathbb C}\|=\|A\|\). Applying this identity to \(A-K\) in the preceding argument yields \(\essnorm{A_{\mathbb C}}=\essnorm{A}\). For a general weighted Orlicz space we use only the two-sided estimates above.

\subsection{From multiplication operators to three diagonals}

We first compare the results for a single real diagonal with the estimates obtained when the two shifts are added.

\begin{theorem}[{(Ramos-Fern\'andez and Salas-Brown, \cite[Theorem~3.2]{RamosSalas2020})}]\label{lit:orlicz}
For a bounded multiplication operator \(M_d\) on a real Orlicz sequence space \(\ell_\varphi\), one has \(\essnorm{M_d}=d^*\).
\end{theorem}

The formula in Theorem~\ref{lit:orlicz} holds for the full class in Definition~\ref{def:orlicz}. One step in the proof of the lower estimate deserves clarification. Equation~(3.1) of~\cite[p.~1412]{RamosSalas2020} uses \(e_k\rightharpoonup0\) to conclude that \(\|Ke_k\|\to0\) for every compact \(K\). The definition on p.~1409 of that paper allows \(\varphi(t)=t\) for \(t\ge0\). In this case the space is \(\ell_1\) and the rank-one operator \(Kx=(\sum_j x_j)e_1\) satisfies \(Ke_k=e_1\) for every \(k\).

The lower estimate follows directly from the subspace argument in the proof of Theorem~\ref{prop:ratio}. For \(0<t<d^*\), the set \(A=\{n:|d_n|>t\}\) is infinite and \(\|M_dx\|\ge t\|x\|\) on the range of \(P_A\). No compact operator is bounded below there. This gives \(\essnorm{M_d}\ge d^*\), and truncation gives the reverse inequality. The same argument applies to every positive weight.

Theorem~\ref{lit:orlicz} treats one diagonal. In the 2025 paper in the Gulf Journal of Mathematics, Castillo, Chaparro and Chaparro~\cite[Theorems~2.1, 3.2 and~4.4]{Castillo2025} show that a multiplier on a weighted power space is bounded precisely for bounded symbols and compact precisely for symbols in \(c_0\). For a bounded multiplier they obtain \(\|M_d\|=\|d\|_\infty\) and \(\essnorm{M_d}=d^*\). For order-continuous K\"othe sequence spaces, Ramos-Fern\'andez, Rivera-Sarmiento and Salas-Brown~\cite[Theorem~2]{Rivera2024} obtain it when the coordinate functionals form a Schauder basis of the dual. Schep~\cite[Theorem~4.4]{Schep2023} treats central operators on complex atomic Banach lattices. For different spaces, Kiwerski and Tomaszewski~\cite{KiwerskiTomaszewski} use the multiplier norm of the tail. They allow both scalar fields. We take the real case and follow the numbering of their preprint.

\begin{theorem}[{(Kiwerski and Tomaszewski, \cite[Theorem~4.3]{KTpreprint})}]\label{lit:kt}
Let \(X,Y\) be real K\"othe sequence spaces with the Fatou property and let \(d\in\mathcal M(X,Y)\). If \(X\) is reflexive or \(Y\) is separable, then \(\essnorm{M_d}=\lim_N\|d_{>N}\|_{\mathcal M(X,Y)}\).
\end{theorem}

For \(X=\ell_\varphi(\omega)\) one has \(\|d_{>N}\|_{\mathcal M(X,X)}=\sup_{n>N}|d_n|\). Thus Theorem~\ref{lit:kt} yields the scalar formula whenever its hypotheses hold.

The multiplier results of~\cite{Castillo2025} are recovered when \(\varphi(t)=|t|^p\), with \(1\le p<\infty\). Once the two off-diagonals are added, the essential norm also depends on the relative sizes of adjacent weights. Theorem~\ref{prop:ratio} quantifies this dependence, and Theorem~\ref{prop:power} extends the comparison with weighted power spaces to the essential norm of the whole operator.

\begin{theorem}[{(El-Shabrawy, \cite[Theorems~3.17(6) and~3.18]{ElShabrawy2022})}]\label{lit:bi}
For \(1\le p<\infty\) and real sequences \(a,b\), the lower bidiagonal matrix \(M_a+RM_b\) defines a compact operator on \(\ell_p\) if and only if \(a,b\in c_0\).
\end{theorem}

El-Shabrawy works over \(\mathbb C\) and proves the case \(p=1\) in~\cite[Theorem~3.17(6)]{ElShabrawy2022}. Immediately before Theorem~3.18, he identifies the case \(1<p<\infty\) as a special case of Theorem~3.2 of Patra, Birbonshi and Srivastava~\cite{Patra2019}. Theorem~\ref{prop:ratio}~\textnormal{(iii)} recovers this real criterion for unit weights, \(\varphi(t)=|t|^p\) and \(c=0\). It also covers three diagonals on \(\ell_\varphi(\omega)\) when the ratios \(r_n\) and \(1/r_n\) are bounded. Part~\textnormal{(iv)} quantifies how the two directions of the weight ratios enter the lower and upper estimates.

A linear operator is pointwise continuous if it preserves coordinatewise convergence to zero. For the next result, both pointwise continuity and the condition on bounded coordinatewise null sequences pass from \(K\) to \(K_{\mathbb C}\) by considering real and imaginary parts separately. The Fatou property is unchanged since the positive cones coincide.

\Needspace{6\baselineskip}
\begin{theorem}[{(Quevedo-Enciso, Ramos-Fern\'andez and Salas-Brown, \cite[Theorem~4.1]{Quevedo2026})}]\label{lit:point}
Let \(X\) be a real K\"othe sequence space with the Fatou property. A bounded pointwise continuous operator \(K:X\to X\) is compact if and only if \(\|Kx^{(m)}\|_X\to0\) for every bounded sequence \((x^{(m)})\) in \(X\) converging coordinatewise to zero.
\end{theorem}

The criterion of Quevedo-Enciso, Ramos-Fern\'andez and Salas-Brown in the Gulf Journal of Mathematics tests all bounded coordinatewise null sequences. Its real form, Theorem~\ref{lit:point}, gives Lemma~\ref{lem:column} upon testing the normalized unit vectors. For a bounded tridiagonal operator satisfying the hypotheses of Theorem~\ref{prop:ratio}, this single test is also sufficient. Indeed, the coordinate estimates in the proof of that theorem give
\[
\|T\widehat e_n\|\to0\quad\Longrightarrow\quad
a,b,c\in c_0\quad\Longrightarrow\quad T\text{ is compact}.
\]

The distinction between coordinatewise and weak convergence is important here. Counterexample~\ref{cex:published} shows that weak convergence to zero of the normalized coordinates can fail even under global doubling. Theorem~\ref{prop:ratio} gives quantitative bounds for the essential norm even in this situation. In the companion preprint~\cite[Counterexample~7.10]{PavlovZlatanov2026}, we show why such a reduction to one sequence cannot be made for general Musielak--Orlicz generators without further hypotheses.

\subsection{Decreasing weights and the constants in the comparison}

We use the modular \(\sum_n\omega_n\varphi(x_n)\) of Section~5 of~\cite{Ramos2025}. Sections~2--4 of that paper use \(\sum_n\varphi(\omega_nx_n)\). What is called a Young function in~\cite[Section~2]{Ramos2025} is the restriction to \([0,\infty)\) of an Orlicz function in Definition~\ref{def:orlicz}. We reserve the term \(N\)-function for the two additional growth conditions there. The cited paper concerns complex sequences. For real coefficients the estimates at the beginning of this section transfer the comparison up to constant factors. We state this real form below.

\begin{theorem}[{(Ramos-Fern\'andez, Ramos-Salas and Salas-Brown, \cite[Theorems~6 and~7]{Ramos2025})}]\label{lit:decreasing}
Suppose \(1\le\omega_n/\omega_{n+1}\le2\) for every \(n\). Then the matrix \(T\) with real coefficients is bounded on the real space \(\ell_\varphi(\omega)\) if and only if \(a,b,c\in\ell_\infty\). If \(\varphi\) also satisfies the global \(\Delta_2\) condition, the essential norm of a bounded \(T\) is comparable to \(S=a^*+b^*+c^*\).
\end{theorem}

Compared with Theorem~\ref{lit:decreasing}, Theorem~\ref{prop:ratio} allows increasing and oscillating weights as long as \(r_n\) and \(1/r_n\) remain bounded. It gives the compactness criterion and the essential-norm estimates without any doubling assumption. Under the eventual restriction~\eqref{eq:weight}, the direct real estimates of Corollary~\ref{cor:external} yield \(S/4\le\essnorm{T}\le2S\). Example~\ref{rem:sharp} shows that neither constant can be improved uniformly.

For an example beyond the doubling hypothesis take \(\omega_n=2^{-n}\) and \(\varphi(t)=e^{t^2}-1\). Remark~\ref{rem:external-delta2} shows that \(\Phi^\omega\notin\delta_2\). Corollary~\ref{cor:external} still gives \(1\le\essnorm{I+R+L}\le4\).

Formula~(25) in~\cite[Theorem~7]{Ramos2025} asserts comparability. Corollary~\ref{cor:external} establishes this comparison in the real setting considered here. We discuss separately two steps in the proof of the lower bound.

The first step on p.~17 of~\cite{Ramos2025} invokes Lemma~2 of that paper to deduce \(\|K\widehat e_n\|\to0\) for every compact \(K\). The last step in the proof of Lemma~2 on p.~16 uses the inclusion \(\ell_{\varphi^*}(\omega)\subseteq c_0(\delta')\), where \(\delta'_n=\|e_n\|_{\ell_{\varphi^*}(\omega)}\). The distinction between the whole space and its heart is essential here. The unit ball estimate preceding~(21) in~\cite[p.~14]{Ramos2025} gives boundedness of the normalized coordinates. Their convergence to zero follows on the heart, as explained in Section~\ref{sec:dual}. For example, with \(\varphi(t)=e^{t^2}-1\) and \(\omega_n=2^{-n}\), take \(x_n=\sqrt{\log(1+2^n)}\) as in the example following Corollary~2.8 of~\cite{PavlovZlatanov2026}. Since \(2^{-n}\varphi(x_n/2)\le2^{1/4}2^{-3n/4}\), we have \(\widetilde{\Phi^\omega}(x/2)<\infty\), yet \(\delta_nx_n=1\) for all \(n\).

Global doubling of \(\varphi\) ensures equality with the heart for the original space. It does not ensure the corresponding equality for the complementary space. Counterexample~\ref{cex:published} exhibits \(z\in\ell_{\varphi^*}(\omega)\) with \(\delta'_nz_n\to1\) and a bounded functional \(f\) with \(f(\widehat e_n)\to1\). The same series defines a bounded complex-linear functional in the setting of~\cite{Ramos2025}, since \(|f(x)|\le f(|x|)\). Thus the hypotheses of Lemma~2 alone do not ensure its conclusion. The proof of Theorem~\ref{prop:ratio} instead isolates each diagonal on an infinite-dimensional coordinate subspace.

The second step concerns the passage from the three individual estimates to their sum on p.~17 of~\cite{Ramos2025}, immediately after the estimate involving \(b^*/2\). Writing \(E=\essnorm{T}\), the inequalities established independently in Corollary~\ref{cor:external} give
\[
a^*\le E,\qquad b^*\le2E,\qquad c^*\le E,\qquad
S=a^*+b^*+c^*\le4E.
\]

The bound \(S\le2E\) at that point in the cited proof fails even when the normalized coordinates are weakly null. In Example~\ref{rem:printed-constant}, a permutation of the coordinates of \(\ell_2\) gives \(S=3\) and \(E=1\) over either scalar field. This concerns the numerical bound in the proof and leaves the comparison in~(25) intact.

Kami\'nska and Masty{\l}o~\cite[p.~268]{Kaminska2002} credit Wnuk with the general result stated in their Theorem~5.1. We record the particular example they give in the remark following that theorem.

\begin{theorem}[{(Kami\'nska and Masty{\l}o, \cite[Theorem~5.1 and the remark on p.~269]{Kaminska2002})}]\label{lit:schur}
Let
\[
\varphi(t)=(1+t)\log(1+t)-t
\]
for \(t\ge0\), extended evenly. For every strictly positive \(\omega\in\ell_1\), the space \(\ell_\varphi(\omega)\) has the Schur property, that is, every weakly convergent sequence converges in norm.
\end{theorem}

Since \(\|\widehat e_n\|=1\), the Schur property in Theorem~\ref{lit:schur} rules out weak convergence of these vectors to zero for every positive summable weight. Counterexample~\ref{cex:published} exhibits a specific functional for the geometric weight and explains the role of the complementary space.

\Needspace{8\baselineskip}
\subsection{Weighted Hilbert spaces and power behaviour at zero}

\begin{theorem}[{(Caicedo, Ramos-Fern\'andez and Salas-Brown, \cite[Theorems~2.1, 3.2 and~4.1]{Caicedo2023})}]\label{lit:hilbert}
On the real weighted Hilbert space \(\ell_2(\omega)\) put \(d_n=\|e_n\|\). The tridiagonal matrix \(T\) is bounded if and only if the sequences \(a_n\), \(b_nd_{n+1}/d_n\) and \(c_nd_n/d_{n+1}\) are bounded. It is compact if and only if all three tend to zero. For bounded \(T\), its essential norm is comparable to the sum of the limit superiors of their absolute values.
\end{theorem}

In the notation of Caicedo, Ramos-Fern\'andez and Salas-Brown, the main, upper and lower diagonals are \(u=a\), \(v=c\) and \(w=b\), respectively. Their coordinate weight is \(d_n=\sqrt{\omega_n}\) in our convention. Equality of the real and complex essential norms on \(\ell_2(\omega)\) gives the real comparison in Theorem~\ref{lit:hilbert}. For the exact power \(\varphi(t)=|t|^p\), conjugation by \(V_{p,\omega}\) and Theorem~\ref{prop:ratio} with unit weights give the corresponding criteria with \(d_n=\omega_n^{1/p}\) for every positive weight. No growth assumption on \(\omega\) is needed in this special case.

Albanese and Mele allow real or complex scalars. We state their weighted composition criteria for a single shift on a real space.

\begin{theorem}[{(Albanese and Mele, \cite[Theorems~3.4 and~3.12]{Albanese2023})}]\label{lit:shifts}
Let \(1\le p<\infty\) and let \(\omega\) be a positive weight. On \(\ell_p(\omega)\), \(R\) is bounded if and only if \((r_n)\) is bounded and compact if and only if \(r_n\to0\). The corresponding criteria for \(L\) are boundedness of \((1/r_n)\) and convergence of \(1/r_n\) to zero.
\end{theorem}

In the notation of Albanese and Mele, the coordinate weight in both spaces is \(v_n=\omega_n^{1/p}\). For \(R\), the first output is zero and the remaining indices map \(n+1\) to \(n\). The sequence in their criteria is therefore \((v_{n+1}/v_n)^p=r_n\). For \(L\), the index map sends \(n\) to \(n+1\), giving the sequence \(0,1/r_1,1/r_2,\ldots\). The two tests in Theorem~\ref{lit:shifts} concern the individual shifts. Theorem~\ref{prop:power} treats their sum with a multiplier.

For a general \(\varphi\) with \(\varphi(t)\sim\kappa t^p\) at zero, Theorem~\ref{prop:power} assumes \(\omega_n\to\infty\) and allows arbitrary adjacent ratios. Its key step is~\eqref{eq:tail-equivalence}, which gives equality of the essential norms of the entire operator in~\eqref{eq:transference}. The conclusion is stronger than a comparison with three scalar limit superiors. For example, take \(\varphi(t)=e^{t^2}-1\) and \(\omega_n=n^d\), where \(d>0\). For both \(I+R+L\) and \(I+R-L\), all three normalized absolute limit superiors equal one. Corollary~\ref{cor:toeplitz} gives \(\essnorm{I+R+L}=3\) and \(\essnorm{I+R-L}=\sqrt5\).

For constant coefficients, the tridiagonal matrix is Toeplitz. Setting the Hankel term equal to zero in the estimate of Ehrhardt, Hagger and Virtanen~\cite{EhrhardtHaggerVirtanen2021} gives the norm identity for the complex matrix. The equality of norms under complexification on \(\ell_p\) gives the following real form. We use the numbering of their preprint.

\begin{theorem}[{(Ehrhardt, Hagger and Virtanen, \cite[Theorem~7]{EHVpreprint})}]\label{lit:toeplitz}
Let \(1\le p<\infty\) and \(\alpha,\beta,\gamma\in\R\). For \(A=\alpha I+\beta R+\gamma L\) on the real space \(\ell_p\), one has \(\essnorm{A}=\|A\|_{\ell_p\to\ell_p}\).
\end{theorem}

In Corollary~\ref{cor:toeplitz} the diagonals need only converge after normalization. Theorem~\ref{prop:power} transfers the essential norm to \(\ell_p\), where \(T(\Omega)-T_0\) is compact. The proof of the corollary establishes the identity in Theorem~\ref{lit:toeplitz} directly by shifting the input beyond the first \(N\) coordinates. For \(p=2\) it also gives the exact value by means of real trigonometric sums.

For a band matrix \(A=(a_{jk})_{j,k\in\mathbb Z}\) on \(\ell_p(\mathbb Z)\), write \(\sigma_{\mathrm{op}}(A)\) for its set of limit operators. A matrix \(B=(b_{jk})\) belongs to this set if there are integers \(h_m\) with \(|h_m|\to\infty\) such that
\[
 b_{jk}=\lim_{m\to\infty}a_{j+h_m,k+h_m}
 \qquad(j,k\in\mathbb Z).
\]

The entries are uniformly bounded, so every such sequence of translates has an entrywise convergent subsequence by diagonal selection. The bandwidth is fixed, hence this convergence is uniform on every finite set of rows or columns. This verifies the richness hypothesis of Hagger, Lindner and Seidel~\cite{Hagger2016}. For scalar entries, Proposition~5.23 of their preprint identifies the quotient norm in their Theorem~3.2 with the usual essential norm, also for \(p=1\). Since the entries are real, the limit operators of \(A_{\mathbb C}\) are precisely the complexifications of the limit operators of \(A\). The norm identities at the beginning of this section therefore give the following real version.

\begin{theorem}[{(Hagger, Lindner and Seidel, \cite[Theorem~3.2 and Proposition~5.23]{HLSpreprint})}]\label{lit:limits}
Let \(1\le p<\infty\) and let \(A\) be a band operator on the real space \(\ell_p(\mathbb Z)\). Then
\[
\essnorm{A}=\max_{B\in\sigma_{\mathrm{op}}(A)}\|B\|_{\ell_p(\mathbb Z)\to\ell_p(\mathbb Z)}.
\]
\end{theorem}

To compare Theorem~\ref{lit:limits} with Corollary~\ref{cor:toeplitz}, extend \(T(\Omega)\) by zero to the nonpositive indices. This preserves its essential norm, since extension by zero and compression to the positive indices both preserve compactness and do not increase operator norms. The limits at \(-\infty\) and \(+\infty\) are zero and the bilateral matrix with constant diagonals \(\alpha,\beta,\gamma\), respectively. The latter has norm \(\|T_0\|\). Indeed, compression gives one inequality, and translating any finitely supported bilateral vector sufficiently far to the right gives the reverse inequality by density. Thus Theorem~\ref{lit:limits} gives the same value for \(\essnorm{T(\Omega)}\) as our direct computation. The passage from the weighted Orlicz norm to the power norm in Theorem~\ref{prop:power} also applies to operators with no band representation.

\Needspace{8\baselineskip}
\subsection{Relation to the companion work on finite-band operators}

Both papers work over \(\R\). The companion preprint~\cite[Theorem~3.1]{PavlovZlatanov2026} characterizes boundedness and compactness of finite-band matrices between possibly different Musielak--Orlicz sequence spaces through reindexed diagonal multiplier spaces and their tails, without assuming doubling. For a bounded finite-band operator \(F:X\to Y\) between K\"othe sequence spaces with a Fatou target, the limiting output tail norm \(L(F)=\lim_N\|Q_NF\|\) satisfies
\[
\tfrac12L(F)\le\essnorm{F}\le L(F)
\]
by~\cite[Proposition~6.3]{PavlovZlatanov2026}. Equality \(\essnorm{F}=L(F)\) holds if the domain is reflexive or if the Musielak--Orlicz target satisfies \(\delta_2\), by Proposition~6.3 and Theorem~3.1 of the preprint, respectively.

For tridiagonal matrices, Corollary~6.5 of~\cite{PavlovZlatanov2026} gives the individual bounds in~\eqref{eq:original7} when \(1\le\omega_n/\omega_{n+1}\le2\) for every \(n\). In that proof, Lemma~4.1~\textnormal{(ii)} of the preprint combines the three separate estimates. Here Theorem~\ref{prop:ratio} treats bounded ratios in both directions. Its proof uses separated coordinate sets and gives estimates in terms of the two limiting ratios. Example~\ref{rem:sharp} establishes optimality of the constants in~\eqref{eq:ratio-sum} for each prescribed pair of these limits.

For exact powers, formula~(6.2) of~\cite{PavlovZlatanov2026} gives the normalized coefficient tests. Theorem~\ref{prop:power} establishes equality of essential norms for every bounded operator on the common space under an asymptotic power hypothesis. Corollary~\ref{cor:toeplitz} then gives the norm of the entire limiting matrix, retaining the signs of its coefficients.

Counterexample~7.6 of~\cite{PavlovZlatanov2026} already shows that global doubling alone does not ensure weak convergence of the normalized coordinates to zero. Counterexample~\ref{cex:published} below uses the example of Kami\'nska and Masty{\l}o in Theorem~\ref{lit:schur} to exhibit the failure of the inclusion for the complementary space at the specific weight \(\omega_n=2^{-n}\).

\section{Illustrative examples and counterexamples}\label{sec:examples}

We first illustrate the dependence of \(\delta_2\) on the weights. We then compare the coefficient tests of Theorems~\ref{prop:ratio} and~\ref{prop:power}, compute exact essential norms and verify the optimality of the constants in~\eqref{eq:ratio-sum}. The last two examples concern weak convergence.

\subsection{Doubling and the direction of the weights}

\begin{example}\label{ex:rescue}
We use a variant of the construction in Section~6 of the author's version of Zlatanov~\cite[Proposition~6.1 and Example~1]{Zlatanov2008}. There, affine pieces and a rapidly increasing weight allow the weighted space to coincide with its heart even though the generating function fails \(\Delta_2(0)\). Here we specify the slopes directly and compute the constants and a summable error sequence in~\eqref{eq:delta2}.

For \(k\ge0\) put \(t_k=2^{-2^k}\) and \(m_k=2^{-k^2}\), so that \(t_{k+1}=t_k^2\). Let \(g=m_k\) on \((t_{k+1},t_k]\) for \(k\ge1\) and \(g=1\) on \((t_1,\infty)\), and put \(\varphi(t)=\int_0^{|t|}g(u)\,du\) and \(\omega_n=1/\varphi(t_n/2)\). Since \(g\) is positive and nondecreasing, \(\varphi\) is a convex Orlicz function, and \(g\le m_k\) on \((0,t_k]\).

The intervals \([t_{k+1},t_k/2]\) play the role of the affine intervals in~\cite[(16)]{Zlatanov2008}, and the ratios of their left to right endpoints are \(2t_k\), a summable sequence. The function \(\varphi\) is not doubling near zero. Indeed, for \(k\ge1\) we have \(\varphi(t_k)\le m_kt_k\), and \(g=m_{k-1}\) on \((t_k,2t_k]\) because \(2t_k\le t_{k-1}\). Hence \(\varphi(2t_k)/\varphi(t_k)\ge1+m_{k-1}/m_k=1+2^{2k-1}\).

On the intervals \(G_k=[2t_{k+1},t_k/2]\), \(k\ge1\), there is a uniform doubling bound. These intervals are nonempty because \(t_k\le\frac14\). For \(t\in G_k\), \(\varphi(2t)-\varphi(t)\le m_kt\) and \(\varphi(t)\ge m_k(t-t_{k+1})\ge m_kt/2\), so \(\varphi(2t)\le3\varphi(t)\).

Moreover, \(\Phi^\omega\in\delta_2\) with \(K=3\) and \(\eta=1\). Indeed, \(\omega_n\varphi(t)\le1\) if and only if \(t\le t_n/2\), and every such \(t>0\) lies in some \(G_k\) with \(k\ge n\) or in some interval \((t_k/2,2t_k)\) with \(k\ge n+1\). (For \(t=0\) there is nothing to prove.) In the second case, \(\varphi(2t)\le\varphi(4t_{n+1})\le4m_nt_{n+1}\), because \(4t_{n+1}\le t_n\). Since \(\varphi(t_n/2)\ge m_n(t_n/2-t_{n+1})\ge m_nt_n/4\), we may take \(\varepsilon_n=4\omega_nm_nt_{n+1}\). The estimate \(\varepsilon_n\le16t_{n+1}/t_n=16\cdot2^{-2^n}\) gives summability. Finally, \(\varphi(t_{n+1}/2)\le m_{n+1}t_{n+1}/2\). Together with the lower bound above this gives \(\omega_{n+1}/\omega_n\ge m_nt_n/(2m_{n+1}t_{n+1})=2^{2n+2^n}\).

Consequently, Proposition~\ref{thm:heart} gives \(\ell_{\Phi^\omega}=h_{\Phi^\omega}\) and \(c_{00}\) is dense. The output-tail formula of Lemma~\ref{cor:operator-tails} also holds, although \(\varphi\) is not doubling near zero.
\end{example}

\begin{example}\label{ex:nonglobal}
Let \(\omega_n=2^{-n}\) and define
\[
\varphi(t)=
\begin{cases}
0,&t=0,\\
e^{-1/t},&0<t\le1/4,\\
e^{-4}(16t-3),&t>1/4.
\end{cases}
\]

The last branch is the tangent line at \(1/4\). Since \(t\mapsto e^{-1/t}\) is convex on \((0,\frac12)\), \(\varphi\) is a convex Orlicz function. It is not doubling near zero, since \(\varphi(2t)/\varphi(t)=e^{1/(2t)}\) for \(0<t\le1/8\). For \(t\ge\frac14\), \(\varphi(2t)/\varphi(t)=(32t-3)/(16t-3)\le5\). This is the summable-weight case of Fuentes and Hern\'andez~\cite[Theorem~3]{Fuentes1988} discussed in Remark~\ref{rem:external-delta2}. Lemma~\ref{lem:external-delta2}~\textnormal{(iv)} gives \(\Phi^\omega\in\delta_2\) with \(K=5\) and \(\varepsilon_n=2^{-n}\varphi(\frac12)\), and~\eqref{eq:weight} holds. Hence Corollary~\ref{cor:external} applies, although \(\varphi\) is not globally doubling. Since \(\inf_n\omega_n=0\), Lemma~\ref{lem:external-delta2}~\textnormal{(i)} gives no reduction to a doubling function here.

For the same function take instead \(\omega_n=2^{n^2}\). Then \(r_n=2^{2n+1}\to\infty\), and \(L\) is a contraction because the weights increase. For large \(n\),
\[
s_n=\varphi^{-1}(2^{-n^2})=1/(n^2\log2).
\]

Hence \(\|L\widehat e_{n+1}\|=\delta_n/\delta_{n+1}=n^2/(n+1)^2\to1\). By Lemma~\ref{lem:column}, \(L\) fails to be compact. This shows why the local growth hypothesis in Corollary~\ref{prop:compactL}~\textnormal{(ii)} cannot simply be omitted.

We compare the second weight with the hypotheses of Cui, Hudzik, Kumar and Maligranda~\cite[Theorems~3.2 and~3.3, pp.~202--203]{Cui2004}. For the atoms \(A_j=\{j\}\) and \(\tau(n)=n+1\), their \(a_j\) and \(b_j\) are our \(\omega_j\) and \(\rho_j\), respectively. Here \(\rho_1=0\) and \(\rho_{n+1}=2^{-2n-1}\), so \(\rho_j\to0\) and \(\sum_j\rho_j<\infty\), whereas \(\sum_j\omega_j=\infty\). The function satisfies \(\Delta_2\) at infinity. Thus the second alternative in their Theorem~3.3, as printed, applies to this example, yet \(C_\tau=L\) is not compact.

The proof on p.~203 begins by asserting implication~(3.1) and uses it in the last step to pass from modular convergence to norm convergence. For \(z^{(n)}=L\widehat e_{n+1}\) and all sufficiently large \(n\), we have
\[
\widetilde{\Phi^\omega}(z^{(n)})=\omega_n\varphi(s_{n+1})=2^{-2n-1}\to0,
\qquad \|z^{(n)}\|_{\Phi^\omega}=\frac{n^2}{(n+1)^2}\to1.
\]

Hence summability of the ratios together with doubling at infinity does not imply~(3.1) of~\cite{Cui2004}. Summability of the atom masses would give the family condition by Lemma~\ref{lem:external-delta2}~\textnormal{(iv)}. The necessary condition in their Theorem~3.2 and the global doubling case of Theorem~3.3 are unaffected.

\end{example}

\begin{example}\label{ex:increasing}
Let \(\varphi(t)=e^{t^2}-1\). The normalized function \(\varphi(t)/(e-1)\) occurs in Finol, Gonz\'alez and W\'ojtowicz~\cite[p.~85]{Finol2014}. We use \(\varphi\) with two increasing weights. Since \(u\le e^u-1\le(e-1)u\) for \(0\le u\le1\), we have \(\varphi(2t)\le4(e-1)\varphi(t)\) for \(0\le t\le1/2\). Hence \(\Phi^\omega\in\delta_2\) with zero errors for every weight with \(\inf_n\omega_n>0\), by Lemma~\ref{lem:external-delta2}~\textnormal{(ii)}.
\begin{enumerate}
\item Let \(\omega_n=n^\alpha\) with \(\alpha>0\). For \(x_n=n^{-(\alpha+1)/2}/\log(n+1)\) and every \(\lambda>0\), \(\widetilde{\Phi^\omega}(\lambda x)\le C_\lambda+(e-1)\lambda^2\sum_n\frac1{n\log^2(n+1)}<\infty\), where \(C_\lambda\) accounts for the finitely many \(n\) with \(\lambda x_n>1\). Hence \(x\in h_{\Phi^\omega}\), although \(\omega_n\to\infty\). Without the logarithm, the lower bound \(e^u-1\ge u\) gives a divergent harmonic series in the modular for every \(\lambda>0\). Here \(\sigma^\pm_\infty=1\), so for bounded \(T\) we obtain \(\max\{a^*,b^*,c^*\}\le\essnorm{T}\le a^*+b^*+c^*\). In particular, \(\essnorm{R}=\essnorm{L}=1\), and \(a_n=1/\log(n+1)\), \(b_n=n^{-1/3}\), \(c_n=(-1)^n/\sqrt n\) define a compact \(T\) for every \(\alpha>0\).

\item Let \(\omega_n=2^n\). For \(x_n=2^{-n/2}/n\), \(\widetilde{\Phi^\omega}(\lambda x)\le C_\lambda+(e-1)\lambda^2\pi^2/6\) for every \(\lambda>0\), and \(\widetilde{\Phi^\omega}(Rx)=2\widetilde{\Phi^\omega}(x)\). Here \(\sigma^+_\infty=2\) and \(\sigma^-_\infty=1\), so~\eqref{eq:ratio-essential} gives \(\max\{a^*,b^*,c^*/2\}\le\essnorm{T}\le a^*+2b^*+c^*\), the mirror image of~\eqref{eq:original7}. Theorem~\ref{prop:power} sharpens this to \(\max\{a^*,\sqrt2b^*,c^*/\sqrt2\}\le\essnorm{T}\le a^*+\sqrt2b^*+c^*/\sqrt2\).
\end{enumerate}
\end{example}

\Needspace{6\baselineskip}
\subsection{Rapidly growing weights and normalized coefficients}

\begin{example}\label{ex:fail}
Let \(\varphi(t)=|t|^p\) with \(1\le p<\infty\), and let \(\omega_n=2^{n^2}\), so that \(\omega_{n+1}/\omega_n=2^{2n+1}\) and \(\delta_n=\omega_n^{1/p}\).
\begin{enumerate}
\item \(T_1=RM_b\) with \(b_n=2^{-(2n+1)/p}\to0\) satisfies \(\widetilde{\Phi^\omega}(T_1x)=\widetilde{\Phi^\omega}(x)\). It is an isometry with \(\|Q_NT_1\widehat e_n\|=1\) for \(n\ge N\), so Lemma~\ref{cor:operator-tails} gives \(\essnorm{T_1}=1\), and \(T_1\) is not compact although \(b\in c_0\).
\item \(T_2=M_cL\) with \(c_n=2^{(2n+1)/p}\to\infty\) satisfies
\[
\widetilde{\Phi^\omega}(T_2x)=\sum_{m\ge2}\omega_m|x_m|^p\le\widetilde{\Phi^\omega}(x).
\]

Since \(T_2\widehat e_{n+1}=\widehat e_n\), each output tail has norm one. Thus
\[
\|T_2\|=\essnorm{T_2}=1,
\]
although \(c\notin\ell_\infty\).
\end{enumerate}
Thus the hypothesis \(\sigma^\pm<\infty\) in Theorem~\ref{prop:ratio} cannot be dropped, either for boundedness or for compactness.
\end{example}

The boundedness and noncompactness in Example~\ref{ex:fail} also follow from the weighted composition criteria of Albanese and Mele~\cite[Theorems~3.4 and~3.12]{Albanese2023}. Each nonzero entry becomes one after normalization. In our notation, \(\widetilde\beta_n=1\) for \(T_1\) and \(\widetilde\gamma_n=1\) for \(T_2\). Thus~\eqref{eq:power-bounds} gives \(\essnorm{T_1}=\essnorm{T_2}=1\). These factors are also the single-diagonal case of~\cite[(6.2)]{PavlovZlatanov2026} with the same power weight in both spaces. For \(r_n\to1\) the limit superiors simplify to \(\widetilde\beta^*=b^*\) and \(\widetilde\gamma^*=c^*\).

\begin{example}\label{ex:log}
We specialize the family \(M_{a,b,p}(t)=t^p|\log(bt)|^a\) near zero from Gonz\'alez, Sari and W\'ojtowicz~\cite[Example~3.2]{Gonzalez2007} to \(a=1\), \(b=e^{-2}\) and \(p=2\). See also~\cite[pp.~84--85]{Finol2014}. We extend the function along its tangent at \(1\) and study the two shifts for a rapidly growing weight.

Put \(\varphi(0)=0\), \(\varphi(t)=t^2\log(e^2/t)\) for \(0<t\le1\), \(\varphi(t)=3t-1\) for \(t\ge1\), and \(\omega_n=2^{n^2}\). Since \(\varphi''(t)=1-2\log t>0\) on \(0<t<1\) and the two branches agree at \(1\) in value and first derivative, \(2\) and \(3\) respectively, \(\varphi\) is convex. The second derivative does not exist at \(1\). Theorem~\ref{prop:power} does not apply for any \(p\). Indeed, \(\varphi(t)/t^p=t^{2-p}(2+\log(1/t))\) tends to zero if \(p<2\) and to infinity if \(p\ge2\) as \(t\downarrow0\). Since \(\omega_n\ge2\), Lemma~\ref{lem:external-delta2}~\textnormal{(i)} shows that the affine part of \(\varphi\) does not affect the space. Moreover, \(\varphi(2t)\le4\varphi(t)\) for \(0\le t\le1/2\), so \(\Phi^\omega\in\delta_2\).

Let \(s_n=\varphi^{-1}(2^{-n^2})\) and \(L_n=2+\log(1/s_n)\), so that \(s_n^2L_n=2^{-n^2}\). Then \(\widehat\varphi_n(t)=t^2(1+\log(1/t)/L_n)\) for \(0<t\le1\). Since \(L_n\) increases, \(\widehat\varphi_{n+1}\le\widehat\varphi_n\) on \([0,1]\). Put \(\kappa_n=L_{n+1}/L_n\) and \(u=\log(1/t)\). For \(C_0\ge1\) with \(C_0^2\ge\kappa_n\), we have
\[
\widehat\varphi_n(t/C_0)=\frac{t^2}{C_0^2}\Bigl(1+\frac{\log C_0+u}{L_n}\Bigr)\le t^2\Bigl(1+\frac u{L_{n+1}}\Bigr)=\widehat\varphi_{n+1}(t),
\]
because \(L_n\ge2\) and \(1+\log C_0\le C_0^2\). Dividing \(2L_n=4+n^2\log2+\log L_n\) by \(L_n\) and using \((\log L_n)/L_n\to0\), we obtain \(L_n\sim n^2(\log2)/2\) and \(\kappa_n\to1\). Thus~\eqref{eq:neighbor} holds eventually for every \(C_0>1\). Since \(s_n/s_{n+1}=2^{n+1/2}\sqrt{\kappa_n}\), we have \(\widehat b^*=\limsup_n|b_n|2^{n+1/2}\) and \(\widehat c^*=\limsup_n|c_n|2^{-n-1/2}\). For bounded \(T\), Proposition~\ref{thm:adjacent} and Lemma~\ref{lem:neighbor}~\textnormal{(ii)} give, upon letting \(C_0\downarrow1\),
\[
\max\{a^*,\widehat b^*,\widehat c^*\}\le\essnorm{T}\le a^*+\widehat b^*+\widehat c^*.
\]

For example, \(RM_b\) with \(b_n=2^{-n}\) is bounded and not compact, with \(\essnorm{RM_b}=\sqrt2\), and \(M_cL\) with \(c_n=2^n\to\infty\) is bounded, with \(\essnorm{M_cL}=1/\sqrt2\). The sequence \(x_n=2^{-n^2/2}n^{-2}\) satisfies \(\omega_n\varphi(x_n)=n^{-4}(2+2\log n+\frac{\log2}2n^2)\), so \(\widetilde{\Phi^\omega}(x)<\infty\).
\end{example}

\Needspace{16\baselineskip}
\subsection{Exact norms and sharp constants}

\begin{example}\label{ex:exact}
For the weight \(\omega_n=2^n\), each of the functions \(t^2\), \(e^{t^2}-1\) and \((1+|t|)\log(1+|t|)-|t|\) satisfies the hypotheses of Theorem~\ref{prop:power} with \(p=2\) and \(\kappa=1,1,1/2\), respectively. The third function is the one in the example of Kami\'nska and Masty{\l}o~\cite[p.~269]{Kaminska2002}. We have \(\widetilde\beta_n=\sqrt2\,b_n\) and \(\widetilde\gamma_n=c_n/\sqrt2\), and Corollary~\ref{cor:toeplitz} gives the exact values in Table~\ref{tab:exact}. The second and third columns give the bounds from Theorems~\ref{prop:ratio} and~\ref{prop:power}, respectively.

\begin{table}[!ht]
\centering\small
\caption{Bounds and exact essential norms for \(\omega_n=2^n\) and \(p=2\)}\label{tab:exact}
\renewcommand{\arraystretch}{1.2}
\begin{tabular*}{\textwidth}{@{\extracolsep{\fill}}lccc@{}}
\toprule
Operator & Theorem~\ref{prop:ratio} & Theorem~\ref{prop:power} & \(\essnorm{T}\)\\
\midrule
\(R+L\) & \([1,\,3]\) & \([\sqrt2,\,3/\sqrt2]\) & \(3/\sqrt2\approx2.121\)\\
\(R+L-2I\) & \([2,\,5]\) & \([2,\,2+3/\sqrt2]\) & \(2+3/\sqrt2\approx4.121\)\\
\(I+R-L\) & \([1,\,4]\) & \([\sqrt2,\,1+3/\sqrt2]\) & \(3\sqrt{10}/4\approx2.372\)\\
\bottomrule
\end{tabular*}
\end{table}

For \(R+L\) and \(R+L-2I\) the maximum in~\eqref{eq:real-exact-norm} occurs at \(u=1\) and \(u=-1\), respectively. For \(I+R-L\), the polynomial under the square root in~\eqref{eq:real-exact-norm} is \(\frac{11}{2}+\sqrt2u-4u^2\). Its maximum occurs at \(u=\sqrt2/8\), and neither bound of Theorem~\ref{prop:power} is attained. For \(\omega_n=n^d\) with \(d>0\), the same three operators have essential norms \(2\), \(4\) and \(\sqrt5\), respectively. For \(\omega_n=2^{n^2}\), the operator \(R+L\) is unbounded, while \(I+RM_b+L\) with \(b_n=2^{-n-1/2}\) has \(\widetilde\beta_n=1\) and \(\widetilde\gamma_n\to0\), and hence essential norm \(2\).
\end{example}

\begin{example}\label{ex:steps}
Let \(1\le p<\infty\) and suppose \(\varphi(t)/t^p\to\kappa\in(0,\infty)\) as \(t\downarrow0\). Fix \(M>1\) and take the step weights \(\omega_n=M^{\lfloor(n-1)/2\rfloor}\), that is, \((1,1,M,M,M^2,M^2,\ldots)\). Then \(\essnorm{R+L}=1+M^{1/p}\), whereas Theorem~\ref{prop:ratio} only gives the interval \([1,1+M]\). For the geometric weights \(\omega_n=M^{n/2}\), which are comparable to the step weights up to fixed factors, Corollary~\ref{cor:toeplitz} gives \(M^{1/(2p)}+M^{-1/(2p)}\), and Theorem~\ref{prop:ratio} gives \([1,1+M^{1/2}]\).

Indeed, for \(T=R+L\), the ratio \(\omega_{n+1}/\omega_n\) equals \(1\) for odd \(n\) and \(M\) for even \(n\), so, with \(z_0=0\) and \(k\ge1\), \((T(\Omega) z)_{2k-1}=M^{1/p}z_{2k-2}+z_{2k}\) and \((T(\Omega) z)_{2k}=z_{2k-1}+M^{-1/p}z_{2k+1}\).

Under the natural identifications of the even and odd coordinate subspaces with \(\ell_p\), the map from even to odd coordinates is \(B=I+M^{1/p}R\) and the map from odd to even coordinates is \(C=I+M^{-1/p}L\). For any compact perturbation, compression to each of these two maps gives \(\essnorm{T(\Omega)}\ge\max\{\essnorm{B},\essnorm{C}\}\). Conversely, given compact approximants \(K_B,K_C\), put them in the two off-diagonal positions and set the diagonal blocks to zero. This defines a compact \(K\), and the direct \(\ell_p\)-sum norm gives \(\|T(\Omega)-K\|=\max\{\|B-K_B\|,\|C-K_C\|\}\).

Taking infima proves equality for the essential norms. Both blocks are Toeplitz operators of the form considered in Theorem~\ref{lit:toeplitz}. The argument in Corollary~\ref{cor:toeplitz} gives \(\essnorm{B}=1+M^{1/p}\) and \(\essnorm{C}=1+M^{-1/p}\). Now~\eqref{eq:transference} gives the stated value. Thus comparable weights can give different essential norms.

For the alternating weights \(1,M,1,M,\ldots\) and the exact power \(\varphi(t)=|t|^p\), conjugation by \(V_{p,\omega}\) is valid even though the weights do not tend to infinity. The two maps become \(M^{-1/p}(I+R)\) and \(M^{1/p}(I+L)\), respectively. The same calculation gives \(\essnorm{R+L}=2M^{1/p}\).
\end{example}

\begin{example}\label{rem:printed-constant}
Take \(\varphi(t)=t^2\) and \(\omega_n=1\). On each block \(\{3k+1,3k+2,3k+3\}\), \(k\ge0\), let \(T\) fix the first coordinate and interchange the other two. Thus \(a_{3k+1}=b_{3k+2}=c_{3k+2}=1\), and all other coefficients vanish. This permutation is an isometry of the real space \(\ell_2\). Since \(\|Q_NT\|=1\) for every \(N\), Lemma~\ref{cor:operator-tails} gives \(\essnorm{T}=1\). Here \(a^*=b^*=c^*=1\), so the lower estimate \(S/2\) in the proof of~\cite[Theorem~7, p.~17]{Ramos2025} would give \(1\ge3/2\). The same permutation is an isometry of complex \(\ell_2\), and the calculation is unchanged. For unit weights this example attains the lower bound \(S/3\) in~\eqref{eq:ratio-sum}.
\end{example}

\Needspace{6\baselineskip}
\begin{example}\label{rem:sharp}
Fix \(u,v\ge1\). We construct a weight with \(\sigma_\infty^+=u\) and \(\sigma_\infty^-=v\) for which both constants in~\eqref{eq:ratio-sum} are attained. Let \(\varphi(t)=|t|\), so that \(\delta_n=\omega_n\) and \(\|x\|_{1,\omega}=\sum_n\omega_n|x_n|\). Starting with \(\omega_1=1\), define \(\omega_{n+1}=r_n\omega_n\) by setting \(r_{4k+2}=1/v\) and \(r_{4k+3}=u\) for \(k\ge0\), with all remaining ratios equal to one.

For the lower constant, take \(a_{4k+1}=1\), \(b_{4k+2}=v\) and \(c_{4k+3}=u\) for \(k\ge0\), and set every other coefficient equal to zero. On each block of four coordinates, \(T\) fixes the first coordinate and sends the second and fourth to the third with factors \(v\) and \(u\), respectively. The third input coordinate has zero image. Since \(vr_{4k+2}=u/r_{4k+3}=1\), the three nonzero columns have norm one on the normalized unit vectors. Summing the column estimates in \(\ell_1(\omega)\) gives \(\|T\|=1\). By~\eqref{eq:ratio-essential}, \(\essnorm{T}\ge a^*=1\). Hence \(\essnorm{T}=1=(a^*+b^*+c^*)/(1+u+v)\).

For the upper constant, \(\|R\widehat e_n\|=r_n\) and \(\|L\widehat e_{n+1}\|=1/r_n\). We have \(\Phi^\omega\in\delta_2\) since \(\varphi(2t)=2\varphi(t)\). Testing the output tails in Lemma~\ref{cor:operator-tails} and using~\eqref{eq:ratio-essential} gives \(\essnorm{R}=u\) and \(\essnorm{L}=v\). Choosing the shift with the larger essential norm yields equality in the upper bound of~\eqref{eq:ratio-sum}, since \(S=1\) for either shift. With \(u=1\) and \(v=2\), the weight satisfies~\eqref{eq:weight} at every index, and the two constructions give the constants \(1/4\) and \(2\) in Corollary~\ref{cor:external}.

The individual shift bounds can also be attained with geometric weights. For \(\omega_n=q^n\), \(q>0\), the same column calculation gives \(\essnorm{R}=q\) and \(\essnorm{L}=q^{-1}\). For \(q>1\) these attain the upper estimate for \(R\) and the lower estimate for \(L\) in~\eqref{eq:ratio-essential}. Taking \(q=1/2\) gives the lower estimate for \(R\) and the upper estimate for \(L\) in~\eqref{eq:original7}.
\end{example}

\begin{example}\label{rem:schatten}
For \(\varphi(t)=t^2\), the isometry \(V_{2,\omega}\) takes \(L\) on \(\ell_2(\omega)\) to the weighted shift \(M_{\widetilde\gamma}L\) on \(\ell_2\), where \(\widetilde\gamma_n=r_n^{-1/2}\). If \(\widetilde\gamma_n\to0\), the shift is compact. In that case its nonzero singular values are the numbers \(\widetilde\gamma_n\) arranged in nonincreasing order, since the product of the shift and its adjoint is diagonal with entries \(\widetilde\gamma_n^2\).

For \(\omega_n=n!\), \(R\) is unbounded and \(\widetilde\gamma_n=(n+1)^{-1/2}\). Thus \(L\) belongs to the Schatten class \(S_q\) exactly for \(q>2\), since \(\sum_n(n+1)^{-q/2}<\infty\) exactly in this range. In particular, \(L\) is not Hilbert--Schmidt. For \(\omega_n=2^{n^2}\), we have \(\widetilde\gamma_n=2^{-n-1/2}\), so \(L\) is trace class and \(R\) is unbounded. For \(\omega_n=2^{-n^2}\), the forward coefficients \(r_n^{1/2}=2^{-n-1/2}\) are summable, so \(R\) is trace class and \(L\) is unbounded.

The same real coefficients occur in two classical operator models. For \(\omega_n=n!\), the weights of the adjoint shift are those of integration on the normalized monomials \(z^n/\sqrt{n!}\) of the standard Fock space, starting at \(n=1\). Omitting the constant monomial removes one singular value. The same threshold \(q>2\) follows from Mengestie~\cite[Corollary~4 of the preprint, \(g(z)=z\)]{Mengestie2014}. For the weights \(2^{\pm n^2}\), the coefficients \(2^{-n-1/2}\) equal \(2^{-3/2}2^{-k}\) with \(k=n-1\). The sequence \((2^{-k})_{k\ge0}\) occurs in Donoghue's shift and its adjoint~\cite[Examples~1 and~2]{Donoghue1957}. These comparisons concern the matrices of the operators. The singular values above were computed directly over \(\R\).

Under~\eqref{eq:weight}, both shifts are bounded and neither is compact, since~\eqref{eq:original7} gives \(\essnorm{L}\ge1\) and \(\essnorm{R}\ge1/2\).
\end{example}

\subsection{Weak convergence and the direction of the weights}

\begin{counterexample}\label{cex:published}
We specialize the example of Kami\'nska and Masty{\l}o~\cite[remark following Theorem~5.1, p.~269]{Kaminska2002} to a geometric weight. They establish the Schur property for this function and every positive summable weight. We give an explicit functional for the chosen weight to identify the step in the proof of~\cite[Lemma~2, p.~16]{Ramos2025} that requires an additional hypothesis.

Let \(\varphi(t)=(1+|t|)\log(1+|t|)-|t|\) and \(\omega_n=2^{-n}\). These weights satisfy~\eqref{eq:weight} at every index. The derivative on the positive half-line is \(\log(1+t)\). Since \(\varphi(t)\sim t^2/2\) at zero and \(\varphi(t)\sim t\log t\) at infinity, \(\varphi\) is an \(N\)-function. It satisfies the global \(\Delta_2\) condition. Indeed, \(1+2s\le(1+s)^2\) gives, for \(t\ge0\), \(\varphi(2t)=2\int_0^t\log(1+2s)\,ds \le4\int_0^t\log(1+s)\,ds=4\varphi(t)\).

For \(u\ge0\), the conjugate is \(\varphi^*(u)=e^u-u-1\). Put \(z_n=n\log2\). Since \(\sum_n2^{-n}\varphi^*(z_n/2)\le\sum_n2^{-n/2}<\infty\), we have \(z\in\ell_{\varphi^*}(\omega)\). By the weighted pairing in Section~\ref{sec:dual}, \(f(x)=\sum_n2^{-n}z_nx_n\) defines a bounded functional on \(\ell_\varphi(\omega)\).

Put \(s_n=\varphi^{-1}(2^n)\), so that \(\widehat e_n=s_ne_n\). Since \(\varphi(t)\sim t\log t\) at infinity, \(s_n\log s_n\sim2^n\). Taking logarithms gives \(\log s_n+\log\log s_n=n\log2+o(1)\), and hence \(\log s_n\sim n\log2\). It follows that \(f(\widehat e_n)=\frac{n\log2}{\log s_n}\,\frac{s_n\log s_n}{2^n}\to1\).

This computation agrees with the Schur property in Theorem~\ref{lit:schur}. It also shows directly that the normalized coordinates need not converge weakly to zero under the hypotheses of~\cite[Lemma~2]{Ramos2025}. In particular, the rank-one operator \(Kx=f(x)\widehat e_1\) satisfies \(\|K\widehat e_n\|\to1\).

We now check the inclusion used in the last sentence of the proof of Lemma~2 in~\cite{Ramos2025}. Since \(\varphi^*(u)\sim e^u\) as \(u\to\infty\), we have \((\varphi^*)^{-1}(2^n)\sim n\log2\). With \(\delta'_n=1/(\varphi^*)^{-1}(2^n)\), this gives \(\delta'_nz_n\to1\). Hence \(z\in\ell_{\varphi^*}(\omega)\) but \(z\notin c_0(\delta')\).
\end{counterexample}

\begin{example}\label{ex:reversed}
We keep the function of Counterexample~\ref{cex:published} and replace \(2^{-n}\) by \(2^n\). The power series for \(e^{2u}\) shows that \((e^{2u}-1-2u)/u^2\) is increasing for \(u>0\). Thus \(\varphi^*(2u)\le(e^2-3)u^2\le2(e^2-3)\varphi^*(u)\) for \(0<u\le1\), so \(\varphi\in\nabla_2(0)\). For \(\omega_n=2^n\), Corollary~\ref{prop:weak-increasing} gives \(\widehat e_n\rightharpoonup0\). Every compact operator on this space therefore sends the normalized coordinates to zero in norm. Counterexample~\ref{cex:published} shows what changes when the weights are replaced by \(2^{-n}\).

For \(\varphi(t)=|t|\) the \(N\)-function hypothesis fails. For any positive weight, \(f(x)=\sum_n\omega_nx_n\) defines a bounded functional on \(\ell_1(\omega)\) with \(f(\widehat e_n)=1\) for all \(n\). Thus weak convergence to zero fails for every weight.
\end{example}

\section{Conclusions}\label{sec:conclusions}

Bounded adjacent weight ratios and their reciprocals allow one to test boundedness and compactness directly on the three diagonals. The best constants in the comparison with \(a^*+b^*+c^*\) depend on the limit superiors of the ratios in both directions. For normalized Musielak--Orlicz spaces with bounded shifts, Proposition~\ref{thm:adjacent} also gives a direct lower bound in terms of normalized coefficients. Both lower estimates hold even in spaces where the normalized coordinate vectors fail to converge weakly to zero.

When \(\omega_n\to\infty\) and \(\varphi(t)\sim\kappa t^p\) at zero, the weighted Orlicz and power norms become proportional on tails. This yields equality of essential norms for every bounded operator on the common space. For tridiagonal matrices it leads to explicit tests on the signed normalized coefficients and, when these coefficients converge, to the norm of a constant-coefficient operator on \(\ell_p\).

\end{document}